\documentclass[11pt]{article}
\usepackage[numbers,sort&compress]{natbib}
\usepackage{enumerate}
\usepackage{amscd}
\usepackage{amsmath}
\usepackage{latexsym}
\usepackage{amsfonts}
\usepackage{amssymb}
\usepackage{amsthm}
\usepackage{verbatim}
\usepackage{mathrsfs}
\usepackage{enumerate}
\usepackage{hyperref}

\theoremstyle{plain}\newtheorem{definition}{Definition}[section]
\theoremstyle{definition}\newtheorem{theorem}{Theorem}[section]
\theoremstyle{plain}\newtheorem{lemma}[theorem]{Lemma}
\theoremstyle{plain}
\theoremstyle{plain}\newtheorem{prop}[theorem]{Proposition}
\theoremstyle{remark}
\usepackage{xcolor}

\newcommand{\B}{\Big}

\newcommand{\s}{\mathrm{div}}
\newcommand{\R}{\mathbb{R}}
\newcommand{\be}{\begin{equation}}
\newcommand{\ee}{\end{equation}}
 \newcommand{\ba}{\begin{aligned}}
 \newcommand{\ea}{\end{aligned}}

  \newcommand{\f}{\frac}
    
  \newcommand{\ben}{\begin{enumerate}}
   \newcommand{\een}{\end{enumerate}}

\newcommand{\Rmnum}[1]{\expandafter\@slowromancap\romannumeral #1@}

\allowdisplaybreaks

\numberwithin{equation}{section}
\UseRawInputEncoding
\begin{document}
\title{Energy preservation of weak solutions
of the compressible isentropic Navier--Stokes equations via the density }
\author{ Yanqing Wang\footnote{ College of Mathematics and Information Science, Zhengzhou University of Light Industry, Zhengzhou, Henan  450002,  P. R. China Email: wangyanqing20056@gmail.com}
\;~ and\, \,
Yulin Ye\footnote{Corresponding author. School of Mathematics and Statistics,
Henan University,
Kaifeng, 475004,
P. R. China. Email: ylye@vip.henu.edu.cn   }}
\date{}
\maketitle
\begin{abstract}
In  the spirit of the renormalized technique for energy conservation recently
introduced by Demmel and  Wiedemann  
in \cite{[DW]} and the correspondence between the density in the compressible flow and the pressure in the incompressible fluid mentioned by Sun, Wang and Zhang in \cite{[SWZ]}, we study the energy preservation of weak solutions
of the compressible isentropic Navier--Stokes equations involving the density only.
It is shown that the bound of the density   ensures energy
conservation of weak solutions of this system without vacuum.
We also prove that an upper bound on the density and the condition
$
  \nabla\sqrt{\rho} \in L^\infty\bigl(0,T;L^{3/2}(\mathbb{T}^3)\bigr)
$
imply the energy equality for weak solutions of this system allowing
vacuum. These results improve almost all energy
conservation class in this system. 
     \end{abstract}
\section{Introduction}
\label{intro}
\setcounter{section}{1}\setcounter{equation}{0}

The classical  viscous  compressible baratropic flow takes the form
\be\left\{\ba\label{ICNS}
	&\rho_t+\nabla \cdot (\rho u)=0, \\
&\rho  u_t+\rho u\cdot\nabla u-\mu\Delta u-(\mu+\lambda)\nabla\text{div\,}u+\nabla
P(\rho )=0,\\
&(\rho, u )|_{t=0}=(\rho_0, u_0 ),
	\ea\right.\ee
 where $\rho,\, u,\,  P $ represent the unknown functions of the
space $x\in  \R^3$   and time $t\geq 0$ representing  the flow density, velocity and the   pressure, respectively. The   state equation of the pressure is  determined by
 \be\label{state equation of the pressure}
 P(\rho)=A \rho^{\gamma},   A>0, \gamma>1.
 \ee
 $\mu$ and $\lambda$ are the coefficients of viscosity, which are assumed to be constants, satisfying the following physical restrictions:
\be\label{nares}
\mu>0,\ 2\mu+3\lambda\ge0.\ee
Global weak solutions of the
isentropic compressible Navier--Stokes equations \eqref{ICNS} were constructed by Lions in \cite{[Lions]}, where
the renormalized of density equation was used and it is required 
$\gamma>9/5$.  Feireisl, Novotn\'y, and Petzeltov\'a
\cite{[FNP]} subsequently relaxed the  condition of $\gamma $ to
$\gamma>3/2$. Jiang and Zhang \cite{JiangZhang2001} proved the existence of global weak
solutions for spherically symmetric compressible isentropic
Navier--Stokes flows \eqref{ICNS} with $\gamma>1$. More recently, Hong, Peng, and Zhu
\cite{HongPengZhu2026} obtained global finite-energy renormalized weak
solutions of system \eqref{ICNS} on the three-dimensional torus $\mathbb T^3$ for
$\gamma>4/3$. Liu and Zhang \cite{[LZ]} established the existence
of global finite-energy weak solutions on $\mathbb R^3$ for
$\gamma>9/8$ in the isentropic compressible Navier--Stokes equations \eqref{ICNS}.
  It should be pointed out that all the  mentioned above weak solutions satisfy an energy inequality 
  \[
\begin{aligned}
 &\int_{\mathbb T^3}\left(\frac12\rho|u|^2+
                  \frac{\rho^\gamma}{\gamma-1}\right)(t)\, dx +\int_0^t\!\!\int_{\mathbb T^3}
       \left[\mu|\nabla u|^2+(\mu+\lambda)|\operatorname{div}u|^2\right]
                       \, dx\, d\tau\\
\leq&\int_{\mathbb T^3}\left(\frac12\rho_0|u_0|^2+
                  \frac{\rho_0^\gamma}{\gamma-1}\right)\, dx.
\end{aligned}
\]
rather than energy equality
\be\label{EI}
\begin{aligned}
 &\int_{\mathbb T^3}\left(\frac12\rho|u|^2+
                  \frac{\rho^\gamma}{\gamma-1}\right)(t)\, dx +\int_0^t\!\!\int_{\mathbb T^3}
       \left[\mu|\nabla u|^2+(\mu+\lambda)|\operatorname{div}u|^2\right]
                       \, dx\, d\tau\\
=&\int_{\mathbb T^3}\left(\frac12\rho_0|u_0|^2+
                  \frac{\rho_0^\gamma}{\gamma-1}\right)\, dx.
\end{aligned}
\ee

A natural question is to determine the minimal regularity that guarantees
the energy equality for weak solutions. Starting with the work of Yu
\cite{[Yu2]}, a number of sufficient conditions have been established (see \cite{[Yu2],[NNT],[YWW],[CZZZ],[Liang],[WY23],[ADSW]},
).
We list the energy equality criteria below.
A weak-solution of the  
isentropic compressible Navier--Stokes equations \eqref{ICNS} satisfies the energy identity if one of the following conditions is valid: 
\begin{itemize}
\item \textbf{Serrin type:}
  \begin{itemize}
  \item 
Yu \cite{[Yu2]}:
\be\label{yu}
0\leq \rho\leq C<\infty,
 \nabla\sqrt{\rho}\in L^\infty(0,T;L^2(\mathbb T^d)),
u\in L^p(0,T;L^q(\mathbb T^d)),
  p\geq4,\quad q\geq6;
\ee
  \item 
Chen, Liang, Wang, and Xu \cite{[CLWX]}: bounded domains with physical boundaries;
\end{itemize}

\item \textbf
{Lions--Shinbrot type and  Beir\~{a}o da Veiga-Yang \cite{[BY]} type: in terms of the velocity:}
\begin{itemize}      

\item Nguyen, Nguyen and Tang \cite{[NNT]}: \be\ba\label{NNT}
&0<  c_{1}\leq\rho\leq c_{2}<\infty,  v\in L^{\infty}(0,T; L^{2}
(\mathbb{T}^{3})), \nabla v\in L^{2}(0,T; L^{2}(\mathbb{T}^{3})),   \\&\sup_{t\in(0,T)}\sup_{|h|<\varepsilon}|h|^{-\f12}
\|\rho(\cdot+h,t)-\rho(\cdot,t)\|_{L^{2}(\mathbb{T}^{3})}<\infty,\\
&v\in L^{p}(0,T;L^{q}(\mathbb{T}^{3})) \text{ with}~~ \left\{ \ba &\f{2}{p}+
\f{2}{q}=1, q\geq 4,\\&\f{1}{p}+
\f{3}{q}=1, 3<q< 4;\ea\right.
\ea\ee
\item Wang and Ye \cite{[WY23]}:  
  \be\label{vei}
0<  c_{1}\leq\rho\leq c_{2}<\infty, v\in L^{p}(0,T;L^{q}(\mathbb{T}^{3}))  ~\text{with}~  \f{2}{p}+
\f{2}{q}=1, q\geq 4; \ee
\item 
Ye, Wang, and Wei \cite{[YWW]}: 
\be\ba\label{yww}
0\leq\rho\leq c_2<\infty,
\qquad
\nabla\sqrt{\rho}\in L^4(0,T;L^4(\mathbb T^d)),\\
u\in L^p(0,T;L^q(\mathbb T^3)),
\qquad
\frac{1}{p}+\frac{3}{q}=1,
\qquad 3<q\leq4;
\ea\ee
\item Chen,   Zhang,   Zhang and Zheng \cite{[CZZZ]}: \be\label{czzz}
0 \leq\rho\leq c_{2}<\infty, v\in L^{p}(0,T;L^{q}(\mathbb{T}^{3}))  ~\text{with}~ \f{2}{p}+
\f{2}{q}=1, q\geq 4; \ee  \end{itemize}
\item\textbf{  Berselli-Chiodaroli \cite{[BC]}  type  in terms of the velocity gradient:}
\begin{itemize}  
\item Liang \cite{[Liang]}:
\be \label{lns} \ba
&0<  c_{1}\leq\rho\leq c_{2}<\infty, v\in L^{\infty}(0,T; L^{2}(\mathbb{T}^{3})),       \nabla v\in L^{2}(0,T; L^{2}(\mathbb{T}^{3})), \\
&\nabla v \in L^{p}\left(0, T ; L^{s}(\mathbb{T}^{3})\right) ~\text{with}~ \left\{ \ba
\frac{1}{p}+\frac{3}{s}<2, \ \ \ \ \ \ & \frac{3}{2}<s<\frac{9}{5}, \\
\frac{5}{p}+\frac{6}{s}<5,\ \ \ \  \ \  & \frac{9}{5} \leq s\leq3, \\
\frac{1}{p}+\frac{2}{s+2}<1, \ \ & 3<s<\infty;
\ea\right.\ea\ee
\item 
Wang and Ye \cite{[WY23]}:  
\be\label{WangYe2023}
0<c_1\leq\rho\leq c_2<\infty,
\qquad
\nabla u\in L^p(0,T;L^q(\mathbb T^3)),\text{with}~\left\{ \ba &\frac{1}{p}+\frac{3 }{q}=2,  \  \frac{3 }{2}<q<\frac{9}{5},\\&\frac{1}{p}+\frac{6}{5 q}=1,   \frac{9}{5} \leq q;\ea\right.
\ee
\item  Ye, Wang, and Wei \cite{[YWW]}: 
\be
0 \leq\rho\leq c_{2}<\infty, \nabla v\in L^{p}(0,T;L^{q}(\mathbb{T}^{3}))  ~\text{with}~ \f{1}{p}+
\f{3}{q}=2, \f32<q\leq \f{12}{7};
\ee
  \end{itemize}
\item\textbf{Onsager type:}
\begin{itemize}  
\item   Akramov,   D{e}biec,   Skipper  and Wiedemann
\cite{[ADSW]}:
\be\label{adsw}
\begin{aligned}
&u\in B^\alpha_{3,\infty}\bigl((0,T)\times\mathbb T^d\bigr)
       \cap L^2(0,T;H^1(\mathbb T^d)),\\
&\rho,\rho u\in
       B^\beta_{3,\infty}\bigl((0,T)\times\mathbb T^d\bigr),\\
&0\leq\underline\rho\leq\rho\leq\overline\rho<\infty
       \quad\text{a.e.},\qquad
       p\in C([\underline\rho,\overline\rho]),\\
&0\leq\alpha,\beta\leq1,\qquad
       \beta>\max\left\{1-2\alpha,\frac{1-\alpha}{2}\right\}.
\end{aligned}
\ee

\end{itemize}   \end{itemize}  
On the one hand, in addition to the sufficient conditions mentioned above for the incompressible Navier-Stokes equations via the velocity or its gradient, there exists a energy class in terms of the pressure.
In this
direction, Kukavica~\cite{[Kukavica]} proved that a weak solution
satisfies the energy equality if the pressure is locally square
integrable. Recently, Wang, Yang
and Ye~\cite{[WYY]} deduce energy equality criteria for suitable weak
solutions of the incompressible Navier--Stokes equations involving the pressure
at a first potential blow-up time.
 Very recently, Wang, Wei and Ye \cite{[WWY26]} deduced 
the following energy conservation class  
\begin{enumerate}[(1)]
	\item $\Pi\in L^p(0,T;L^q(\mathbb{R}^{3})),  1/p+1/q=1,  2\le q\le\infty;$ \label{EIL002} \label{EIL001}
	\item $\Pi\in L^p(0,T;L^q(\mathbb{R}^{3})),  1/p+3/q= 2, 3/2\le q<2;$
	\item $\nabla\Pi\in L^p(0,T;L^q(\mathbb{R}^{3})),  1/p+3/q= 3,  1\le q\le6/5;$ \label{EIL003}
	\item $	\nabla\Pi\in L^p(0,T;L^q(\mathbb{R}^{3})),  2/p+3/q= 7/2,  6/5\le q\le2£»$ \label{EIL004}
\end{enumerate}
in 
the incompressible Navier--Stokes equations. Roughly speaking, this means that the pressure guarantees the energy balance law in the incompressible viscus flow.
On the other hand, Sun, Wang and Zhang \cite{[SWZ]}  proved a blow-up criterion in terms of the upper bound of
the density for the strong solution to the 3-D compressible Navier-Stokes
equations with a restriction  on the shear
 viscosity  and the bulk viscosity (see also \cite{[WZ]}) and pointed out that the density in the compressible fluid    corresponds to  the pressure 
 in the incompressible flow.  
Based on this, a natural question whether the density ensures the energy balance law of the  compressible
isentropic Navier-Stokes equations~\eqref{ICNS}.
We formulate our result as follows. For the non-vacuum case, we have
\begin{theorem}\label{the1.1}
Let $(\rho,u)$ be a weak solution of the compressible Navier--Stokes
equations~\eqref{ICNS}. The energy equality \eqref{EI} holds if
\[
0<c_1\leq\rho\leq c_2<\infty.
\]
\end{theorem}
This theorem shows that just
the upper bound of the density implies the energy conservation of weak solutions of the compressible Navier--Stokes
equations in the absence of vacuum. Theorem \ref{the1.1} improves the energy conservation criteria \eqref{NNT}, \eqref{WangYe2023} and \eqref{lns}. For the vacuum compressible flow, we formulate our result as follows:

\begin{theorem}\label{the1.3}
	Let $(\rho,u)$ be a finite-energy weak solution of \eqref{ICNS} on $(0,T)\times\mathbb T^3$. Suppose
	\begin{equation}
		0\le\rho\le\overline\rho,\qquad
		\partial_t\rho\in L^2(0,T;L^{6/5}(\mathbb T^3)).
		\label{v:assumption}
	\end{equation}
	Then the total energy balance holds in the sense of distributions in time,
	\begin{equation}
		\begin{aligned}
			&-\int_0^T\psi'(t)\int
			\left(\frac12\rho|u|^2+\frac{\rho^\gamma}{\gamma-1}\right)\, dx\, dt\\
			&\quad+\int_0^T\psi(t)\int
			\left(\mu|\nabla u|^2+(\lambda+\mu)|\operatorname{div}u|^2\right)\, dx\, dt=0
			\qquad\bigl(\psi\in C_c^\infty(0,T)\bigr).
		\end{aligned}
		\label{v:total-distribution}
	\end{equation}
\end{theorem}
\begin{theorem}\label{the1.2}
Let $(\rho,u)$ be a  finite energy renormalized  weak solution of the compressible Navier--Stokes
equations \eqref{ICNS} in the sense of Definition \ref{def1}. Assume that
\be\label{v:spatial-assumption}
0\leq\rho\leq C<\infty,
\qquad
\nabla\sqrt{\rho}\in
L^\infty(0,T;L^{3/2}(\mathbb T^3)).
\ee
Then the energy equality is valid.
	\end{theorem}

Theorem \ref{the1.2} is  an improvement of previous results \eqref{yu}, \eqref{yww},\eqref{czzz} and \eqref{adsw}. In addition, $\nabla\sqrt{\rho}\in
L^\infty(0,T;L^{3/2}(\mathbb T^3))$ can be replaced by $\partial_t\rho\in L^2(0,T;L^{6/5}(\mathbb T^3))$ in Theorem \ref{the1.2}. Next, we present some comments on the proof of Theorem \ref{the1.1} and \ref{the1.2}.
Unlike estimating  the Constantin-E-Titi \cite{[CET]} type or the  Lions \cite{[Lions2]} type commutator 
such as $(fg)^{\varepsilon}-(f^{\varepsilon}g^{\varepsilon}) $
or $\text{div}(fu)^{\varepsilon}-\text{div}(f^{\varepsilon}u^{\varepsilon}) $ in   works \cite{[Yu2],[NNT],[WY23],[YWW],[CZZZ],[Liang],[ADSW]},
we apply the   renormalized technique recently
introduced by Demmel and  Wiedemann  
in \cite{[DW]}.  Indeed,
Demmel and
Wiedemann shown that a weak solution  $u_1$ as the  horizontal velocity of the 2D anisotropic Navier--Stokes equations
 satisfy
\[
 \begin{aligned}
 &\int_{\mathbb R^2}\beta(u_1(t))\,dx
 +\int_s^t\!\int_{\mathbb R^2}
       \beta''(u_1)(\partial_{x_1}u_1)^2\,dx\,d\tau\\
 &\qquad=\int_{\mathbb R^2}\beta(u_1(s))\,dx
 +\int_s^t\!\int_{\mathbb R^2}
       \Pi\,\beta''(u_1)\partial_{x_1}u_1\,dx\,d\tau .
 \end{aligned}
\]
The authors in \cite{[WWY26]}
demonstrated that, for the weak solutions $u_i$ as the velocity component, there holds 
\be\label{1.17}
\ba
\int_{\mathbb{R}^3}\beta(u_i(t))dx &+\int_s^t\int_{\mathbb{R}^3} \beta^{\prime\prime}(u_i)|\nabla u_i|^2 dxd\tau \\
&=\int_{\mathbb{R}^3}\beta(u_i(s)) dx +\int_s^t\int_{\mathbb{R}^3} \partial_i\Pi \beta^{\prime}(u_i)   dxd\tau.
\ea\ee
under $u\cdot\nabla \Pi$ in $L^1(0,T;L^1(\mathbb{R}^{3}))$.
In this the process, it seems that lower regularity of  the pressure prevents the energy conservation of weak solutions in the incompressible fluid. As mentioned above, the pressure term 
is in terms of the density 
 in the  compressible fluid and the role of pressure and the density seems to be similar, which was mentioned by  Sun, Wang and Zhang in \cite{[SWZ]}.   
    Inspired by the \cite{[DW],[SWZ],[WWY26]}, we show that just the 
the density      
    ensures
    energy preservation of weak solutions
of the compressible isentropic Navier--Stokes equations~\eqref{ICNS}.

The remainder of this paper is organized as follows. Section \ref{section2} is devoted  to the
auxiliary lemmas involving mollifier  and the key inequality .
In section \ref{sec3}, we deal with energy equality of weak solutions without vacuum   and 
 present the proof of Theorem \ref{the1.1}.  
Section \ref{sec4} is devoted to  the energy identity of weak solutions of compressible Navier-Stokes equations   allowing vacuum.
 
\section{Notations and some auxiliary lemmas} \label{section2}

First, we introduce some notations used in this paper.
 For $p\in [1,\,\infty]$, the notation $L^{p}(0,\,T;X)$ stands for the set of measurable functions on the interval $(0,\,T)$ with values in $X$ and $\|f(\cdot,t)\|_{X}$ belonging to $L^{p}(0,\,T)$. The classical Sobolev space $W^{k,p}(\mathbb{T}^d)$ is equipped with the norm $\|f\|_{W^{k,p}(\mathbb{T}^d)}=\sum\limits_{\alpha =0}^{k}\|D^{\alpha}f\|_{L^{p}(\mathbb{T}^d)}$. The space  $C^{\infty}_{b}(\mathbb{T}^d)$ is the bounded smooth functions on $\mathbb{T}^d$. $c_1,c_2$ and $C$ are positive constants.  

{\bf Mollifier kernel in space direction}\\
On the one hand, when we deal with  the non-vacuum case, we will use the stardard mollifier only in spatial direction.
Let $\eta_{\varepsilon}:\mathbb{R}^{d}\rightarrow \mathbb{R}$ be a standard mollifier.i.e. $\eta(x)=C_0e^{-\frac{1}{1-|x|^2}}$ for $|x|<1$ and $\eta(x)=0$ for $|x|\geq 1$, where $C_0$ is a constant such that $\int_{\mathbb{R}^d}\eta (x) dx=1$. For $\varepsilon>0$, we define the rescaled mollifier $\eta_{\varepsilon}(x)=\frac{1}{\varepsilon^d}\eta(\frac{x}{\varepsilon})$. For any function $f\in L^1_{loc}({\mathbb{T}^3})$, its mollified version is defined as
$$f^\varepsilon(x)=(f*\eta_{\varepsilon})(x)=\int_{\mathbb{R}^d}f(x-y)\eta_{\varepsilon}(y)dy,\ \ x\in {\mathbb{T}^3}_\varepsilon,$$
where ${\mathbb{T}^3}_\varepsilon=\{x\in {\mathbb{T}^3}: d(x,\partial{\mathbb{T}^3})>\varepsilon\}.$

We first recall the results involving the mollifier established in
\cite{[NNT]}.
\begin{lemma}(\cite{[NNT]})\label{lem2.1}
Suppose that $f\in L^{p}(0,T;L^{q}(\mathbb{T}^{d}))$. Then for any $\varepsilon>0$, there holds
\be\label{}
\|\nabla f^{\varepsilon}\|_{L^{p}(0,T;L^{q}(\mathbb{T}^{d}))}
\leq C\varepsilon^{-1}\| f\|_{L^{p}(0,T;L^{q}(\mathbb{T}^{d}))},
\ee
and, if $p,q<\infty$
$$
\limsup_{\varepsilon\rightarrow0} \varepsilon\|\nabla f^{\varepsilon}\|_{L^{p}(0,T;L^{q}(\mathbb{T}^{d}))}=0.
$$
Moreover, if $0<c_{1}\leq g\leq c_{2}<\infty$, then there holds, for any $\varepsilon>0$,
\be\ba
\B\|\nabla \f{f^{\varepsilon}}{g^{\varepsilon}}\B\|_{L^{p}(0,T;L^{q}(\mathbb{T}^{d}))}\leq C
\varepsilon^{-1}\|f\|_{L^{p}(0,T;L^{q}(\mathbb{T}^{d}))},
\ea\ee
and if $p,q<\infty$
\be
\limsup_{\varepsilon\rightarrow0} \varepsilon\B\|\nabla \f{f^{\varepsilon}}{g^{\varepsilon}}\B\|_{L^{p}(0,T;L^{q}(\mathbb{T}^{d}))}
=0.\ee
\end{lemma}

\begin{lemma}\label{lem2.6}(\cite{[Liang],[WY23]})
	Assume that $0<\underline{\rho}\leq \rho (x,t)\leq \overline{\rho}<\infty$ and $v\in W^{1,p}(\mathbb{T}^d)$ with $1\leq p\leq \infty$. Then
	\begin{equation}\label{b1}
		\B\|\partial\left(\frac{(\rho v)^\varepsilon}{\rho ^\varepsilon}\right)\B\|_{L^p(\mathbb{T}^d)}\leq C\|\nabla v\|_{L^p(\mathbb{T}^d)}.
	\end{equation}
\end{lemma}
\begin{lemma}(\cite{[Lions2],[YWW]})
	\label{pLionssapce}Let $1\leq p,q,p_1,q_1,p_2,q_2\leq \infty$,  with $\frac{1}{p}=\frac{1}{p_1}+\frac{1}{p_2}$ and $\frac{1}{q}=\frac{1}{q_1}+\frac{1}{q_2}$.
	Let $\partial$ be a partial derivative in space. in addition, if  $ \nabla f \in L^{p_1}(0,T;L^{q_1}(\mathbb{T}^d))$, $g\in L^{p_2}(0,T;L^{q_2}(\mathbb{T}^d))$, then there holds that $$\|{\partial(fg)^\varepsilon}-\partial(f\,{g}^\varepsilon)\|_{L^p(0,T;L^q(\mathbb{T}^d))}\leq C \|\nabla f\|_{L^{p_{1}}(0,T;L^{q_{1}}(\mathbb{T}^d))} \|g\|_{L^{p_{2}}(0,T;L^{q_{2}}(\mathbb{T}^d))},
	$$
	for some constant $C>0$ independent of $\varepsilon$, $f$ and $g$. Moreover, $${\partial{(fg)^\varepsilon}}-\partial{(f\,{g^\varepsilon})}\to 0\quad\text{ in } {L^{p}(0,T;L^{q}(\mathbb{T}^d))},$$
	as $\varepsilon\to 0$ if $p_2,q_2<\infty.$
\end{lemma}
{\bf Mollifier kernel in both time and space directions}\\
On the other hand, when the density allows vacuum, different from above, we need the space-time mollifier in the process of establishing energy conservation. To this end, we first introduce a non-negative even smooth function $\eta$ supported in the space-time ball of radius 1 with its integral equalling to 1. On this basis, we define the rescaled space-time mollifier  $\eta_{\varepsilon}(t,x)=\frac{1}{\varepsilon^{d+1}}\eta(\frac{t}{\varepsilon},\frac{x}{\varepsilon})$ and then
\be\label{tkmoguang}
g^{\varepsilon}(t,x)=\int_{0}^{T}\int_{\mathbb{T}^d}g(s,y)\eta_{\varepsilon}(t-s,x-y)\,dyds
\ee
for any function $g\in L^1_{\rm loc}([0,T)\times\mathbb{T}^d)$. Likewise, in the process to prove Theorem \ref{the1.2} and Theorem \ref{the1.3}, the following Lion's type commutators on space-time mollifying kernel will be used.

\begin{lemma}(\cite{[Lions2],[YWW]})
	\label{pLions}Let $1\leq p,q,p_1,q_1,p_2,q_2\leq \infty$,  with $\frac{1}{p}=\frac{1}{p_1}+\frac{1}{p_2}$ and $\frac{1}{q}=\frac{1}{q_1}+\frac{1}{q_2}$.
	Let $\partial$ be a partial derivative in space or time, in addition, if  $\partial_t f,\ \nabla f \in L^{p_1}(0,T;L^{q_1}(\mathbb{T}^d))$, $g\in L^{p_2}(0,T;L^{q_2}(\mathbb{T}^d))$, then there holds that $$\|{\partial(fg)^\varepsilon}-\partial(f\,{g}^\varepsilon)\|_{L^p(0,T;L^q(\mathbb{T}^d))}\leq C\left(\|\partial_{t} f\|_{L^{p_{1}}(0,T;L^{q_{1}}(\mathbb{T}^d))}+\|\nabla f\|_{L^{p_{1}}(0,T;L^{q_{1}}(\mathbb{T}^d))}\right)\|g\|_{L^{p_{2}}(0,T;L^{q_{2}}(\mathbb{T}^d))},
	$$
	for some constant $C>0$ independent of $\varepsilon$, $f$ and $g$. Moreover, $${\partial{(fg)^\varepsilon}}-\partial{(f\,{g^\varepsilon})}\to 0\quad\text{ in } {L^{p}(0,T;L^{q}(\mathbb{T}^d))},$$
	as $\varepsilon\to 0$ if $p_2,q_2<\infty.$
\end{lemma}

Next lemma will be used to help us to get the integrability of velocity $v$ from its gradient in bounded domain when we deal with the density may contain vacuum. This Poincar\'e inequality is partial motivated by  \cite[Remark 5.1, p4]{[Lions2]} and   \cite[Lemma 3.2, page 47]{[Feireisl2004]}, where the special case $p=2$ is proved.
\begin{lemma}\label{lem2.7}
 Let ${\mathbb{T}^3}\subseteq\mathbb{R}^{d}$ be a bounded domain. Assume that $\nabla v\in L^{p}(0,T;L^{q}({\mathbb{T}^3}))$ with $q<d$  and   $\sqrt{\rho}v \in L^{\infty}(0,T;L^{2}({\mathbb{T}^3})) $, where $0\leq\rho\leq \overline{\rho}<\infty$  and $\int_{{\mathbb{T}^3}}\rho dx\geq c>0$, then there exists a positive constant $C$ which may depend on ${\mathbb{T}^3},\overline{\rho},c$ such that $v\in L^{p}(0,T;L^{\f{dq}{d-q}}({\mathbb{T}^3}))$ and
  \begin{equation}\label{le4-2}
	\|v\|_{L^{p}(0,T;L^{\f{dq}{d-q}}({\mathbb{T}^3}))} \leq C\B(\|\nabla v\|_{L^{p}(0,T;L^{q}({\mathbb{T}^3}))}+ \|\sqrt{\rho}v\|_{L^{\infty}(0,T;L^{2}({\mathbb{T}^3}))}\B).
\end{equation}
In addition, we have $v\in L^{p}(0,T;W^{1,q}({\mathbb{T}^3}))$.
\end{lemma}

To deal with vacuum case, we require the following space¨Ctime commutator estimate. 
\begin{lemma}\label{lem2.8}
Let $\Phi\in L^\infty(I\times\mathbb T^3)\cap\in L^2(I;H^1(\mathbb T^3))$. 
Suppose $0\le\rho\le\overline\rho<\infty$, $\partial_t\rho\in L^2(0,T;L^{6/5}(\mathbb T^3))$, and $u_i\in L^2(0,T;H^1(\mathbb T^3))$. Then there holds that 
\be\lim_{\varepsilon\rightarrow0}
 \int_I\!\!\int_{\mathbb T^3} [\partial_t(\rho u_i)^\varepsilon-(u_i\partial_t\rho)^\varepsilon-\rho\,\partial_tu_i^\varepsilon]\Phi\, dx\, dt  =0.\ee
 \end{lemma}
\begin{proof}

According to the definition of \eqref{tkmoguang}, we know that
\begin{equation}\label{4.58}
 \begin{aligned}
 &\partial_t(\rho u_i)^\varepsilon(t,x)-(u_i\partial_t\rho)^\varepsilon(t,x)
 -\rho(t,x)\partial_tu_i^\varepsilon(t,x)\\=&\frac1\varepsilon\iint_{\mathbb R\times\mathbb R^3}\partial_sK(s,y)
       \rho(t-\varepsilon s,z)u_i(t-\varepsilon s,x-\varepsilon y)\, ds\, dy,\\
 & -\iint_{\mathbb R\times\mathbb R^3} K(s,y)u_i(t-\varepsilon s,x-\varepsilon y)\partial_t\rho(t-\varepsilon s,x-\varepsilon y)\, ds\, dy,\\
 & -\frac1\varepsilon\iint_{\mathbb R\times\mathbb R^3}\partial_sK(s,y)
          \rho(t,x)u_i(t-\varepsilon s,x-\varepsilon y)\, ds\, dy\\
          =          &\frac1\varepsilon\iint_{\mathbb R\times\mathbb R^3}\partial_sK(s,y)
      [\rho(t-\varepsilon s,x-\varepsilon y)-\rho(t,x)]\,u_i(t-\varepsilon s,x-\varepsilon y)\, ds\, dy\\
 &\qquad-\iint_{\mathbb R\times\mathbb R^3} K(s,y)\partial_t\rho(t-\varepsilon s,x-\varepsilon y)\,u_i(t-\varepsilon s,x-\varepsilon y)\, ds\, dy. 
 \end{aligned}
  \end{equation}
By means of the following fact
\[
 \begin{aligned}
 &\rho(t-\varepsilon s,x-\varepsilon y)-\rho(t,x)\\
 &= \rho(t-\varepsilon s,x-\varepsilon y)-\rho(t,x-\varepsilon y) 
   + \rho(t,x-\varepsilon y)-\rho(t,x),
 \end{aligned}
\]
we reformulate \eqref{4.58} as
\begin{equation}
 \partial_t(\rho u_i)^\varepsilon-(u_i\partial_t\rho)^\varepsilon-\rho\,\partial_tu_i^\varepsilon
 =r_{1,\varepsilon}+r_{2,\varepsilon}, 
 \label{v:commutator-definition}
\end{equation}
where
\begin{equation*}
 \begin{aligned}
 r_{1,\varepsilon}(t,x)
 &=\frac1\varepsilon\iint_{\mathbb R\times\mathbb R^3}\partial_sK(s,y)[\rho(t-\varepsilon s,x-\varepsilon y)-\rho(t,x-\varepsilon y)]
                  u_i(t-\varepsilon s,x-\varepsilon y)\, ds\, dy\\
 &\quad-\iint_{\mathbb R\times\mathbb R^3} K(s,y)\partial_t\rho(t-\varepsilon s,x-\varepsilon y)u_i(t-\varepsilon s,x-\varepsilon y)\, ds\, dy,\\
 r_{2,\varepsilon}(t,x)
 &=\frac1\varepsilon\iint_{\mathbb R\times\mathbb R^3}\partial_sK(s,y)[\rho(t,x-\varepsilon y)-\rho(t,x)]
                    u_i(t-\varepsilon s,x-\varepsilon y)\, ds\, dy.
 \end{aligned}
 \tag{\ref{v:commutator-definition}c}
\end{equation*} 
On the one hand, using the integration by parts, we find
\[
 \begin{aligned}
 &\frac1\varepsilon\iint_{\mathbb R\times\mathbb R^3} \partial_sK(s,y)
      [\rho(t-\varepsilon s,x-\varepsilon y)-\rho(t,x-\varepsilon y)]\,u_i(t,x-\varepsilon y)\, ds\, dy\\
 &\qquad-\iint_{\mathbb R\times\mathbb R^3} K(s,y)\partial_t\rho(t-\varepsilon s,x-\varepsilon y)
                      u_i(t,x-\varepsilon y)\, ds\, dy \\ 
= &-\frac1\varepsilon\iint_{\mathbb R\times\mathbb R^3} K(s,y)[-\varepsilon\partial_t\rho(t-\varepsilon s,x-\varepsilon y)]
                  u_i(t,x-\varepsilon y)\, ds\, dy\\
 &\qquad-\iint_{\mathbb R\times\mathbb R^3} K(s,y)\partial_t\rho(t-\varepsilon s,x-\varepsilon y)u_i(t,x-\varepsilon y)\, ds\, dy\\
 =&0 , \end{aligned}
\]
which allows us to rewrite $r_{1,\varepsilon}(t,x)$ as
\be\label{2.14}\ba
&r_{1,\varepsilon}(t,x)\\
 =&\frac1\varepsilon\iint_{\mathbb R\times\mathbb R^3}\partial_sK(s,y)[\rho(t-\varepsilon s,z)-\rho(t,z)]
                          [u_i(t-\varepsilon s,x-\varepsilon y)-u_i(t,x-\varepsilon y)]\, ds\, dy\\
                          &-\iint_{\mathbb R\times\mathbb R^3} K(s,y)\partial_t\rho(t-\varepsilon s,x-\varepsilon y)
                          [u_i(t-\varepsilon s,x-\varepsilon y)-u_i(t,x-\varepsilon y)]\, ds\, dy.
                          \ea\ee
On the other hand, we notice that
\[\ba
 &\frac1\varepsilon\iint_{\mathbb R\times\mathbb R^3}\partial_sK(s,y)[\rho(t,x-\varepsilon y)-\rho(t,x)]
                    u_i(t ,x-\varepsilon y)\, ds\, dy\\=&\frac1\varepsilon\int_{\mathbb R^3} [\rho(t,z)-\rho(t,x)]u_i(t,x-\varepsilon y)
       \left(\int_{\mathbb R}\partial_sK(s,y)\, ds\right) dy\\=&0,
\ea\]
 which means that
\begin{equation}
 \begin{aligned}\label{2.15}
  &r_{2,\varepsilon}(t,x)\\
 =&\frac1\varepsilon\iint_{\mathbb R\times\mathbb R^3}\partial_sK(s,y)[\rho(t,x-\varepsilon y)-\rho(t,x)] [u_i(t-\varepsilon s,x-\varepsilon y)-u_i(t,x-\varepsilon y)]\, ds\, dy.
 \end{aligned} 
\end{equation} 
Consequently,  applying the mean theorem in \eqref{2.14} and H\"older's inequality, we get
\[
\begin{aligned}
 &\|r_{1,\varepsilon}\|_{L^1(I\times\mathbb T^3)}\\\le & \|\partial_t\rho\|_{L^2(0,T;L^{6/5}(\mathbb T^3))}\\
 & \times \iint_{\mathbb R\times\mathbb R^3}\bigl(|s|\,|\partial_sK(s,y)|+K(s,y)\bigr)
        \|u_i(t-\varepsilon s,x-\varepsilon y)-u_i(t,x-\varepsilon y)\|_{L^2(I;L^6(\mathbb T^3))}\, ds\, dy .
\end{aligned}
\]
With the help of continuity of time translations, we get 
\be\lim_{\varepsilon\rightarrow0}\|r_{1,\varepsilon}\|_{L^1(I\times\mathbb T^3)}=0\ee
  For each bounded test apply
\[
 \left|\int_I\!\!\int_{\mathbb T^3} r_{1,\varepsilon}\Phi\, dx\, dt\right|
 \le\|r_{1,\varepsilon}\|_{L^1(I\times\mathbb T^3)}
       \|\Phi\|_{L^\infty(I\times\mathbb T^3)}
\]
to obtain
 \be\lim_{\varepsilon\rightarrow0} \int_I\!\!\int_{\mathbb T^3} r_{1,\varepsilon}\Phi\, dx\, dt=0.\ee
   Multiplying \eqref{2.15}  by test function  $\Phi(t,x)$ and integrating over $I\times \mathbb{T}^3$, we arrive at 
\[
 \begin{aligned}
 &\int_I\!\!\int_{\mathbb T^3} r_{2,\varepsilon}(t,x)\Phi(t,x)\, dx\, dt\\
 &=\frac1\varepsilon\int_{\mathbb R}\!\int_{\mathbb R^3}\partial_sK(s,y)
     \bigg[\int_I\!\!\int_{\mathbb T^3}
     [\rho(t,x-\varepsilon y)-\rho(t,x)]\\
 &\hspace{38mm}{}\times[u_i(t-\varepsilon s,x-\varepsilon y)-u_i(t,x-\varepsilon y)]\Phi(t,x)
                        \, dx\, dt\bigg]\, dy\, ds .
 \end{aligned}
\]
  Change the spatial variable from $x$ to $x-\varepsilon y$   in the term containing $\rho(t,x-\varepsilon y)$, we see that
  \[
 \begin{aligned}
 &\int_I\!\!\int_{\mathbb T^3} r_{2,\varepsilon}(t,x)\Phi(t,x)\, dx\, dt\\
 &=\frac1\varepsilon\int_{\mathbb R}\!\int_{\mathbb R^3}\partial_s K(s,y)
 \bigg[\int_I\!\!\int_{\mathbb T^3}\rho(t,x)[u_i(t-\varepsilon s,x )-u_i(t,x )]
                 \Phi(t,x+\varepsilon y)\, dx\, dt\\
 &\hspace{22mm}{}-\int_I\!\!\int_{\mathbb T^3}\rho(t,x)[u_i(t-\varepsilon s,x-\varepsilon y)-u_i(t,x-\varepsilon y)]
                 \Phi(t,x)\, dx\, dt\bigg]\, dy\, ds,
 \end{aligned}
\]
which further yields
\[
 \begin{aligned}
 &\int_I\!\!\int_{\mathbb T^3} r_{2,\varepsilon}(t,x)\Phi(t,x)\, dx\, dt\\
=&\frac1\varepsilon\int_{\mathbb R}\!\int_{\mathbb R^3}\partial_sK(s,y)
 \bigg[\int_I\!\!\int_{\mathbb T^3}\rho(t,x)[u_i(t-\varepsilon s,x )-u_i(t,x )][\Phi(t,x+\varepsilon y)-\Phi(t,x)]\, dx\, dt\\
 & +\int_I\!\!\int_{\mathbb T^3}\rho(t,x)
 [(u_i(t-\varepsilon s,x )-u_i(t,x ))-(u_i(t-\varepsilon s,x-\varepsilon y)-u_i(t,x-\varepsilon y))]
                     \Phi(t,x)\, dx\, dt\bigg]\, dy\, ds .
 \end{aligned}
\]
By virtue of the mean theorem, we obtain  
\[
 \begin{aligned}
 \|\Phi(t,x+\varepsilon y)-\Phi(t,x)\|_{L^2(I\times\mathbb T^3)}
     &\le\varepsilon|y|\|\nabla\Phi\|_{L^2(I\times\mathbb T^3)},
 \end{aligned}
\]
and
\[
 \begin{aligned}
   &\|(u_i(t-\varepsilon s,x )-u_i(t,x ))-(u_i(t-\varepsilon s,x-\varepsilon y)-u_i(t,x-\varepsilon y))\|_{L^2(I\times\mathbb T^3)}\\
\le&\varepsilon|y|\|\nabla u(t,\cdot)-\nabla u(t-\varepsilon s,\cdot)\|_{L^2(I\times\mathbb T^3)} .
 \end{aligned}
\]
Combining above estimates and the   Cauchy--Schwarz inequality, we deduce 
\[
 \begin{aligned}
 &\left|\int_I\!\!\int_{\mathbb T^3} r_{2,\varepsilon}(t,x)\Phi(t,x)\, dx\, dt\right|\\
 &\le \|\rho\|_{L^\infty(I\times\mathbb T^3)} 
 \int_{\mathbb R}\!\int_{\mathbb R^3}|\partial_sK(s,y)|\,  |y|\\
 &\quad{}\times \big[\|u(t,\cdot)-  u(t-\varepsilon s,\cdot)\|_{L^2(I\times\mathbb T^3)}\|\nabla\Phi\|_{L^2(I\times\mathbb T^3)}\\
 &\qquad\quad +\|\nabla u(t,\cdot)-\nabla u(t-\varepsilon s,\cdot)\|_{L^2(I\times\mathbb T^3)}\|\Phi\|_{L^2(I\times\mathbb T^3)}\big]\, dy\, ds.
 \end{aligned}
\]
which together with the dominated convergence theorem gives 
\be\lim_{\varepsilon\rightarrow0} \int_I\!\!\int_{\mathbb T^3} r_{2,\varepsilon}\Phi\, dx\, dt=0.\ee
The proof of this lemma is completed.
  \end{proof}
  To end this section, we provide the definition of the finite energy renormalized weak solutions.
  \begin{definition}\label{def1}
  	 (Finite-energy renormalized weak solution). Let \(T > 0\), and assume (1.4) and (1.7). A pair \((\rho, u)\), with \(\rho \ge 0\) and \(m = \rho u\), is a \textit{finite-energy renormalized weak solution} of the isothermal system \eqref{ICNS} on \(Q_T\) with initial data \((\rho_0, m_0)\) if the following conditions hold.
  	
  	\begin{itemize}
  		\item[(i)] \textit{Regularity and initial traces.} We have
  		\be\begin{aligned}\label{2.19}
  			\rho &\in L^\infty(0,T; L^\gamma({\mathbb{T}^3})) \cap C_{\mathrm{weak}}([0,T]; L^\gamma({\mathbb{T}^3})),  \\
  			u &\in L^2(0,T; \dot{H}^{1}({\mathbb{T}^3}), \quad \sqrt{\rho}\,u \in L^\infty(0,T; L^2({\mathbb{T}^3}),  \\
  			m &\in C_{\mathrm{weak}}([0,T]; L^1({\mathbb{T}^3})), \quad \rho(0) = \rho_0, \quad m(0) = m_0>0.
  		\end{aligned}\ee
  		
  		\item[(ii)] \textit{Weak continuity and momentum equations.} For every smooth scalar test \(\psi\) on \((0,T) \times {{\mathbb{T}^3}}\),
  		\begin{equation}\label{2.20}
  			\int_0^T \int_{\mathbb{T}^3} (\rho \partial_t \psi + m \cdot \nabla \psi) dxdt= 0. 
  		\end{equation}
  		For every smooth vector test \(\varphi\) on the same set,
  		\begin{equation}\label{2.21}
  			\int_0^T \int_{\mathbb{T}^3} [\rho u\cdot \partial_t \varphi + (\rho u \otimes u) : \nabla\varphi + \rho^\gamma \operatorname{div}\varphi +\mu \nabla u\cdot\nabla\varphi+(\mu+\lambda)\s u \s \varphi] dxdt = 0.   		\end{equation}
  		
  		\item[(iii)] \textit{Renormalized continuity.} For every \(b \in C^1([0,\infty))\) whose derivative is compactly supported,
  		\begin{equation}\label{2.22}
  			\partial_t b(\rho) + \operatorname{div}(b(\rho)u) + (\rho b'(\rho) - b(\rho)) \operatorname{div} u = 0 
  		\end{equation}
  		with initial value \(b(\rho_0)\). Precisely, for every scalar test \(\psi\) as in (ii),
  		\begin{equation}\label{2.23}
  			\int_0^T \int_{\mathbb{T}^3} [b(\rho)\partial_t\psi + b(\rho)u \cdot \nabla\psi - (\rho b'(\rho) - b(\rho)) \operatorname{div} u\,\psi]dxdt + \int_{\mathbb{T}^3} b(\rho_0)\psi(0)dx = 0. 
  		\end{equation}
  		
  		\item[(iv)] \textit{Initial-time energy inequality.} For almost every \(t \in (0,T)\),
  		\begin{equation}\label{2.24}\ba
  			&\int_{\mathbb T^3}\left(\tfrac12\rho|u|^2+\tfrac{\rho^\gamma}{\gamma-1}\right)(t)\, dx
  			+\int_s^t\!\!\int_{\mathbb T^3}
  			\big[\mu|\nabla u|^2+(\mu+\lambda)|\operatorname{div}u|^2\big]\, dx\, d\tau\\
  			&\leq \int_{\mathbb T^3}\left(\tfrac12\rho|u|^2+\tfrac{\rho^\gamma}{\gamma-1}\right)(s)\, dx .
  	\ea	\end{equation}
  	\end{itemize}
  \end{definition}
\section{Energy identity of compressible Navier-Stokes equations in the absence of vacuum}\label{sec3}
In this section, we are concerned with the energy identity of compressible Navier-Stokes equtions with density containing no vacuum.

\begin{prop}\label{pro1}
	Let $u$ be a weak solution to \eqref{ICNS} and $0<\underline{\rho}\leq \rho\leq \overline{\rho}<\infty$.   For each $i=1,2,3$, and each $\beta\in C^2(\R)$ with $\beta(0)=\beta'(0)=0$ and $\beta',\beta'',\beta(z)-z\beta'(z)$ bounded, the component $u_i$ is a renormalized solution, that is, for any 
$0\le s\le t\le T$, it holds
\begin{equation}\label{3.1}
\begin{aligned}
 &\int_{\mathbb{T}^{3}}\rho(t)\beta(u_i(t))\,dx
   +\mu\int_s^t\!\!\int_{\mathbb{T}^{3}}\beta''(u_i)|\nabla u_i|^2\,dx\,d\tau\\
 &\quad+(\mu+\lambda)\int_s^t\!\!\int_{\mathbb{T}^{3}}
      \beta''(u_i)\partial_i u_i\,\operatorname{div}u
        \,dx\,d\tau\\
 &=\int_{\mathbb{T}^{3}}\rho(s)\beta(u_i(s))\,dx
   +\int_s^t\!\!\int_{\mathbb{T}^{3}} \rho^\gamma\beta''(u_i)\partial_i u_i
        \,dx\,d\tau .
\end{aligned}
\end{equation}
	Moreover, for every $0\le s<t\le T$,
	 the following kinetic  energy identity holds  
	\begin{equation}\label{3.4}\ba
			&\frac12\int_{\mathbb{T}^{3}}\rho(t)|u(t)|^2\,dx
		+\int_s^t\!\!\int_{\mathbb{T}^{3}}
		\big[\mu|\nabla u|^2+(\mu+\lambda)|\operatorname{div}u|^2\big]
		\,dx\,d\tau\\
		&=\frac12\int_{\mathbb{T}^{3}}\rho(s)|u(s)|^2\,dx
		+\int_s^t\!\!\int_{\mathbb{T}^{3}} \rho^\gamma\operatorname{div}u
		\,dx\,d\tau.
\ea	\end{equation}
\end{prop}
\begin{proof}
 \underline{\bf Step 1:  Renormalization. }
 
 We use the spatial mollification $f^\varepsilon=\eta_\varepsilon*_x f$
on the torus and let 
\be\label{3.5}
v_i^\varepsilon=\frac{(\rho u_i)^\varepsilon}{\rho^\varepsilon},
\qquad i\in\{1,2,3\}.
\ee
By  straightforward computation, it is easy to show that
 \be\nonumber\ba
 \lim_{\varepsilon\rightarrow0}\|v_i^\varepsilon-u_{i}\|_{L^{2}(0,T;L^2(\mathbb{T}^{3}))}=0,
 \ea\ee
 Due to the definition of weak solutions and the equations \eqref{ICNS}, we have  
 \[
 \rho\in C_{ w}([0,T];L^\gamma(\mathbb{T}^3)),\qquad
 \rho u\in C_{ w}([0,T];L^{2\gamma/(\gamma+1)}(\mathbb{T}^3)).
\]
Thanks to the upper bound of the density, we get
 \be\label{3.6}
 \rho,\ \rho u_i\in C_{ w}([0,T];L^2({\mathbb{T}^3})).
\ee
With the help of  the Riesz representation theorem, for any $\tau\in[0,T]$, we have $\rho(\tau),\ \rho u_i(\tau)\in L^{2}(\mathbb{T}^{3})$ and 
 \be\label{3.7}
 \lim_{\varepsilon\rightarrow0}
 \|\rho^\varepsilon(\tau)-\rho(\tau)\|_{L^2(\mathbb{T}^{3})}=0.
 \ee 
Since $\|1/\rho(t)\|_\infty\le1/\underline\rho$, we can now define
\[
 u_i(\tau)=\frac{(\rho u_i)(\tau)}{\rho(\tau)},\qquad
 \|u_i(\tau)\|_{L^2(\mathbb{T}^{3})}\le\underline\rho^{-1}\|(\rho u_i)(t)\|_{L^2(\mathbb{T}^{3})}
 \le\underline\rho^{-1}\|\rho u_i\|_{L^\infty(0,T;L^2(\mathbb{T}^{3}) )}.
\]
 In addition,  since    
 \[
 \begin{aligned}
 &v_i^\varepsilon(\tau,x)-u_i(\tau,x)\\
 &=\frac{(\rho u_i)^\varepsilon(\tau,x)-\rho^\varepsilon(\tau,x)u_i(\tau,x)}
         {\rho^\varepsilon(\tau,x)}\\
 &=\frac{1}{\rho^\varepsilon(\tau,x)}
   \int\eta_\varepsilon(y)\rho(\tau,x-y)
      [u_i(\tau,x-y)-u_i(\tau,x)]\, dy .
 \end{aligned}
\]
  Minkowski's inequality and the support of the kernel give
\[
 \begin{aligned}
 \|v_i^\varepsilon(\tau)-u_i(\tau)\|_{L^2(\mathbb{T}^{3})}
 &\le\frac{\overline\rho}{\underline\rho}
        \int\eta_\varepsilon(y)
        \|u_i(\tau,\cdot-y)-u_i(\tau,\cdot)\|_{L^2(\mathbb{T}^{3})}\, dy,
 \end{aligned}
\]
which means 
\be\label{3.8}
\lim_{\varepsilon\rightarrow0}\|v_i^\varepsilon(\tau)-u_i(\tau)
\|_{L^2(\mathbb{T}^{3})}=0.
\ee
Now, we rewrite the mollified continuity equation and the $i$th component of the
mollified momentum equation as
\begin{equation}  \label{3.9}
  \partial_t\rho^\varepsilon
  +\operatorname{div}(u\rho^\varepsilon)
  =\operatorname{div}(u\rho^\varepsilon)
   -\operatorname{div}\bigl((\rho u)^\varepsilon\bigr),
\end{equation}
and
\begin{equation}  \label{3.10}
  \begin{aligned}
  &\partial_t(\rho u_i)^\varepsilon
   +\operatorname{div}\bigl(u(\rho u_i)^\varepsilon\bigr)
   -\mu\Delta u_i^\varepsilon
   -(\mu+\lambda)\partial_i\operatorname{div}u^\varepsilon
   +\partial_i(\rho^\gamma)^\varepsilon\\
\qquad=&\operatorname{div}\bigl(u(\rho u_i)^\varepsilon\bigr)
   -\operatorname{div}\bigl((\rho u_i u)^\varepsilon\bigr).
  \end{aligned}
\end{equation}
 Multiplying \eqref{3.9} by
$\beta(v_i^\varepsilon)-v_i^\varepsilon\beta'(v_i^\varepsilon)$
and \eqref{3.10} by $\beta'(v_i^\varepsilon)$,
respectively, and adding the resulting equations, we obtain
\be\ba\label{3.11}
 &\partial_t\rho^\varepsilon
    \bigl[\beta(v_i^\varepsilon)
         -v_i^\varepsilon\beta'(v_i^\varepsilon)\bigr]
    +\beta'(v_i^\varepsilon)\partial_t(\rho u_i)^\varepsilon\\
 &\quad+\operatorname{div}(u\rho^\varepsilon)
    \bigl[\beta(v_i^\varepsilon)
         -v_i^\varepsilon\beta'(v_i^\varepsilon)\bigr]
    +\operatorname{div}\bigl(u(\rho u_i)^\varepsilon\bigr)
       \beta'(v_i^\varepsilon)\\
 &\quad-\mu\Delta u_i^\varepsilon\beta'(v_i^\varepsilon)
    -(\mu+\lambda)\partial_i\operatorname{div}u^\varepsilon
       \beta'(v_i^\varepsilon)
    +\partial_i(\rho^\gamma)^\varepsilon\beta'(v_i^\varepsilon)\\
=&\bigl[\beta(v_i^\varepsilon)
         -v_i^\varepsilon\beta'(v_i^\varepsilon)\bigr]
    \bigl[\operatorname{div}(u\rho^\varepsilon)
         -\operatorname{div}\bigl((\rho u)^\varepsilon\bigr)\bigr]\\
 &\quad+\operatorname{div}\bigl[u(\rho u_i)^\varepsilon
                    -(\rho u_i u)^\varepsilon\bigr]
       \beta'(v_i^\varepsilon).
\ea\ee
With the help of \eqref{3.5}, we infer from $(\rho u_i)^\varepsilon=(v_i^\varepsilon\rho^\varepsilon)$ that
\be\ba\label{3.12}
 &\partial_t\rho^\varepsilon
    \bigl[\beta(v_i^\varepsilon)
         -v_i^\varepsilon\beta'(v_i^\varepsilon)\bigr]
    +\beta'(v_i^\varepsilon)\partial_t(\rho u_i)^\varepsilon\\
=&\partial_t\rho^\varepsilon
    \bigl[\beta(v_i^\varepsilon)
         -v_i^\varepsilon\beta'(v_i^\varepsilon)\bigr]
    +\beta'(v_i^\varepsilon)\partial_t(v_i^\varepsilon\rho^\varepsilon)\\
=&\partial_t\rho^\varepsilon
    \bigl[\beta(v_i^\varepsilon)
         -v_i^\varepsilon\beta'(v_i^\varepsilon)\bigr]
    +\beta'(v_i^\varepsilon)v_i^\varepsilon
         \partial_t\rho^\varepsilon
    +\beta'(v_i^\varepsilon)\rho^\varepsilon
         \partial_tv_i^\varepsilon\\
=&\partial_t\rho^\varepsilon\,\beta(v_i^\varepsilon)
    +\rho^\varepsilon\partial_t\bigl[\beta(v_i^\varepsilon)\bigr]\\
=&\partial_t\bigl[\rho^\varepsilon\beta(v_i^\varepsilon)\bigr].
\ea\ee
 Making use of $(\rho u_i)^\varepsilon=(v_i^\varepsilon\rho^\varepsilon)$ once again, we get
\be\ba\label{3.13}
 &\operatorname{div}(u\rho^\varepsilon)
    \bigl[\beta(v_i^\varepsilon)
          -v_i^\varepsilon\beta'(v_i^\varepsilon)\bigr]
  +\operatorname{div}\bigl(u(\rho u_i)^\varepsilon\bigr)
      \beta'(v_i^\varepsilon)\\
=&u\cdot\nabla\rho^\varepsilon
    \bigl[\beta(v_i^\varepsilon)
          -v_i^\varepsilon\beta'(v_i^\varepsilon)\bigr]
   +u\cdot\nabla(\rho u_i)^\varepsilon\,
       \beta'(v_i^\varepsilon)\\
 &\quad+\rho^\varepsilon
    \bigl[\beta(v_i^\varepsilon)
          -v_i^\varepsilon\beta'(v_i^\varepsilon)\bigr]
       \operatorname{div}u
   +(\rho u_i)^\varepsilon\beta'(v_i^\varepsilon)
       \operatorname{div}u\\
=&u\cdot\nabla\rho^\varepsilon\,\beta(v_i^\varepsilon)
   -u\cdot\nabla\rho^\varepsilon\,v_i^\varepsilon
      \beta'(v_i^\varepsilon)
   +u\cdot\nabla(\rho^\varepsilon v_i^\varepsilon)
      \beta'(v_i^\varepsilon)\\
 &\quad+\rho^\varepsilon
    \bigl[\beta(v_i^\varepsilon)
          -v_i^\varepsilon\beta'(v_i^\varepsilon)\bigr]
       \operatorname{div}u
   +\rho^\varepsilon v_i^\varepsilon
       \beta'(v_i^\varepsilon)\operatorname{div}u\\
=&u\cdot\nabla\rho^\varepsilon\,\beta(v_i^\varepsilon)
   +\rho^\varepsilon u\cdot\nabla\beta(v_i^\varepsilon)
   +\rho^\varepsilon\beta(v_i^\varepsilon)
       \operatorname{div}u\\
=&u\cdot\nabla\bigl[\rho^\varepsilon\beta(v_i^\varepsilon)\bigr]
   +\rho^\varepsilon\beta(v_i^\varepsilon)
       \operatorname{div}u\\
=&\operatorname{div}\bigl[u\rho^\varepsilon
       \beta(v_i^\varepsilon)\bigr].
\ea\ee
Therefore, inserting \eqref{3.12} and \eqref{3.13} into \eqref{3.11}, we see that
\be\nonumber\ba
 &\partial_t\bigl[\rho^\varepsilon\beta(v_i^\varepsilon)\bigr]
  +\operatorname{div}\bigl[u\rho^\varepsilon
       \beta(v_i^\varepsilon)\bigr]
  -\mu\beta'(v_i^\varepsilon)\Delta u_i^\varepsilon\\
 &\quad-(\lambda+\mu)\beta'(v_i^\varepsilon)
       \partial_i\operatorname{div}u^\varepsilon
  +\beta'(v_i^\varepsilon)\partial_i(\rho^\gamma)^\varepsilon\\
=&\bigl[\beta(v_i^\varepsilon)
       -v_i^\varepsilon\beta'(v_i^\varepsilon)\bigr]
    \bigl[\operatorname{div}(u\rho^\varepsilon)
          -\operatorname{div}((\rho u)^\varepsilon)\bigr]\\
 &\quad+\beta'(v_i^\varepsilon)
       \operatorname{div}\bigl[u(\rho u_i)^\varepsilon
                            -(\rho u_i u)^\varepsilon\bigr].
\ea\ee
For any $0\leq s<t\leq T$, integrating above equality over $(s,t)\times \mathbb{T}^3$ and using the integration by parts yield  
\begin{equation}\label{3.14}
 \begin{aligned}
 &\int_{\mathbb{T}^3}\rho^\varepsilon(t)\beta(v_i^\varepsilon(t))\, dx -\int_{\mathbb{T}^3}\rho^\varepsilon(s)\beta(v_i^\varepsilon(s))\, dx 
    +\int_s^t\int_{\mathbb{T}^{3}}\operatorname{div}\big[u\rho^\varepsilon\beta(v_i^\varepsilon)\big] dxd\tau\\
=&\int_s^t\int_{\mathbb{T}^{3}}[\beta(v_i^\varepsilon)-v_i^\varepsilon\beta'(v_i^\varepsilon)]
        [\operatorname{div}(u\rho^\varepsilon)-(\operatorname{div}(\rho u))^\varepsilon] dxd\tau\\
        & +\int_s^t\int_{\mathbb{T}^{3}}\beta'(v_i^\varepsilon)
       [\operatorname{div}(u(\rho u_i)^\varepsilon)-(\operatorname{div}(\rho u_i u))^\varepsilon] dxd\tau\\
 &-\mu\int\beta''(v_i^\varepsilon)\nabla u_i^\varepsilon\cdot\nabla v_i^\varepsilon dxd\tau  -(\mu+\lambda)\int\beta''(v_i^\varepsilon)
           (\operatorname{div}u^\varepsilon)\partial_i v_i^\varepsilon dxd\tau\\
           & +\int_s^t\int_{\mathbb{T}^{3}}(\rho^\gamma)^\varepsilon\beta''(v_i^\varepsilon)\partial_i v_i^\varepsilon dxd\tau.  
 \end{aligned} 
 \end{equation}
For the first two  terms on the left hand side of the \eqref{3.14}, let $\xi=t~\text{or}~s$,  we know that 
\be\nonumber
 \ba
 &\|\rho^\varepsilon(\xi)\beta(v_i^\varepsilon(\xi))
               -\rho(\xi)\beta(u_i(\xi))\|_{L^1(\mathbb{T}^{3})}\\
\quad\le & \|\rho^\varepsilon(\xi)\|_{L^2(\mathbb{T}^{3})}\,\|\beta'\|_\infty
             \|v_i^\varepsilon(\xi)-u_i(\xi)\|_{L^2(\mathbb{T}^{3})}
       +\|\rho^\varepsilon(\xi)-\rho(\xi)\|_{L^2(\mathbb{T}^{3})}\,\|\beta(u_i(\xi))\|_{L^2(\mathbb{T}^{3})}
       \ea
\ee
Consequently, from \eqref{3.7} and \eqref{3.8}, we get
\be\label{3.15}
\lim_{\varepsilon\rightarrow0}\|\rho^\varepsilon(\xi)\beta(v_i^\varepsilon(\xi))
               -\rho(\xi)\beta(u_i(\xi))\|_{L^1(\mathbb{T}^{3})}=0
\ee
For the third term on the left-hand side of \eqref{3.14}, in view of the  Cauchy--Schwarz inequality, we find
\[
 \begin{aligned}
 &\|u\rho^\varepsilon\beta(v_i^\varepsilon)-u\rho\beta(u_i)\|_{L^1(0,T;L^1(\mathbb{T}^{3}))}\\
\le&\|u\|_2\|\rho^\varepsilon\beta(v_i^\varepsilon)-\rho\beta(u_i)\|_{L^2(0,T;L^2(\mathbb{T}^{3}))}, 
 \end{aligned}
\]
which together with \eqref{3.15} implies 
$$\lim_{\varepsilon\rightarrow0}
\|u\rho^\varepsilon\beta(v_i^\varepsilon)-u\rho\beta(u_i)\|_{L^1(0,T;L^1(\mathbb{T}^{3}))}=0.
$$
As a result, we get 
\be\label{3.16}
 \operatorname{div}[u\rho^\varepsilon\beta(v_i^\varepsilon)]
 \rightarrow\operatorname{div}[u\rho\beta(u_i)] .
\ee
in the sense of distribution. Before going further, applying Lions's commutator estimate in Lemma \ref{pLionssapce}, we have
\begin{gather*}
 \lim_{\varepsilon\to0}
 \left\|\operatorname{div}(u\rho^\varepsilon)
       -\operatorname{div}((\rho u)^\varepsilon)\right\|
       _{L^1(0,T;L^1(\mathbb{T}^{3}))}=0,\\
 \lim_{\varepsilon\to0}
 \left\|\operatorname{div}\bigl[u(\rho u_i)^\varepsilon\bigr]
       -\operatorname{div}((\rho u_i u)^\varepsilon)\right\|
       _{L^1(0,T;L^1(\mathbb{T}^{3}))}=0,
\end{gather*}
where we have used
\[
 \rho \in L^\infty(0,T;L^\infty (\mathbb{T}^{3})), ~u\in L^2(0,T;H^1(\mathbb{T}^{3}))~\text{and}~
 \rho u_i\in L^2(0,T;L^2(\mathbb{T}^{3})).
\]
According to the boundness of $\beta',\beta'',\beta(z)-z\beta'(z)$,  
we further obtain
\[
\ba &\lim_{\varepsilon\to0}\int_s^t\int_{\mathbb{T}^{3}}
 \bigl[\beta(v_i^\varepsilon)
       -v_i^\varepsilon\beta'(v_i^\varepsilon)\bigr]
 \bigl[\operatorname{div}(u\rho^\varepsilon)
       -\operatorname{div}((\rho u)^\varepsilon)\bigr]
 \,dx\,d\tau=0,\\ 
& \lim_{\varepsilon\to0}\int_s^t\int_{\mathbb{T}^{3}}
 \beta'(v_i^\varepsilon)
 \bigl[\operatorname{div}\bigl(u(\rho u_i)^\varepsilon\bigr)
       -\operatorname{div}((\rho u_i u)^\varepsilon)\bigr]
 \,dx\,d\tau=0.
\ea\] 
Regarding the dissipation term on the right-hand side of \eqref{3.14}, direct computation gives  
\be\ba\label{3.17}
 &-\mu\int_s^t\int_{\mathbb T^3}
 \beta''(v_i^\varepsilon)\nabla u_i^\varepsilon\cdot\nabla v_i^\varepsilon
 \,dx\,d\tau\\
=&-\mu\int_s^t\int_{\mathbb T^3}
 \bigl[\beta''(v_i^\varepsilon)\nabla u_i^\varepsilon
       -\beta''(u_i)\nabla u_i\bigr]\cdot\nabla v_i^\varepsilon\,dx\,d\tau\\
 &\quad-\mu\int_s^t\int_{\mathbb T^3}
 \beta''(u_i)\nabla u_i\cdot(\nabla v_i^\varepsilon-\nabla u_i)\,dx\,d\tau
 -\mu\int_s^t\int_{\mathbb T^3}\beta''(u_i)|\nabla u_i|^2\,dx\,d\tau\\
=&-\mu\int_s^t\int_{\mathbb T^3}
 \beta''(v_i^\varepsilon)(\nabla u_i^\varepsilon-\nabla u_i)
       \cdot\nabla v_i^\varepsilon\,dx\,d\tau\\
 &\quad-\mu\int_s^t\int_{\mathbb T^3}
 [\beta''(v_i^\varepsilon)-\beta''(u_i)]
       \nabla u_i\cdot\nabla v_i^\varepsilon\,dx\,d\tau\\
 &\quad-\mu\int_s^t\int_{\mathbb T^3}
 \beta''(u_i)\nabla u_i\cdot(\nabla v_i^\varepsilon-\nabla u_i)\,dx\,d\tau\\
 &\quad-\mu\int_s^t\int_{\mathbb T^3}
 \beta''(u_i)|\nabla u_i|^2\,dx\,d\tau.
\ea\ee
To estimate the terms on the right-hand side of \eqref{3.17}, first, due to $\nabla u\in L^2(0,T;L^2(\mathbb{T}^{3}))$, the dominated convergence theorem yields 
\be\label{3.18}
 \lim_{\varepsilon\to0}\int_s^t\int_{\mathbb{T}^{3}}
   \beta''(v_i^\varepsilon)
   (\nabla u_i^\varepsilon-\nabla u_i)
       \cdot\nabla v_i^\varepsilon\,dx\,d\tau=0.
\ee
Invoking the definition of $\beta $, \eqref{3.8} and  the dominated convergence theorem, we also obtain
\be\label{3.19}
 \lim_{\varepsilon\to0}\int_s^t\int_{\mathbb{T}^{3}}
   \bigl[\beta''(v_i^\varepsilon)-\beta''(u_i)\bigr]
       \nabla u_i\cdot\nabla v_i^\varepsilon\,dx\,d\tau=0,
\ee
\be\label{3.20}
 \lim_{\varepsilon\to0}\int_s^t\int_{\mathbb{T}^{3}}
    \beta''(v_i^\varepsilon)|\nabla u_i|^2\,dx\,d\tau
 =
\int_s^t\int_{\mathbb{T}^{3}}
    \beta''(u_i)|\nabla u_i|^2\,dx\,d\tau,
\ee
and
\be\label{3.21}
 \lim_{\varepsilon\to0}\int_s^t\int_{\mathbb{T}^{3}}
   \beta''(v_i^\varepsilon)\nabla u_i
       \cdot(\nabla v_i^\varepsilon-\nabla u_i)\,dx\,d\tau=0.
\ee
Hence, collecting \eqref{3.18}-\eqref{3.21} into \eqref{3.17}, we infer that 
\be\label{3.22}
 -\mu\lim_{\varepsilon\to0}\int_s^t\int_{\mathbb{T}^{3}}
   \beta''(v_i^\varepsilon)\nabla u_i^\varepsilon
       \cdot\nabla v_i^\varepsilon\,dx\,d\tau
 =-\mu
 \int_s^t\int_{\mathbb{T}^{3}}
   \beta''(u_i)|\nabla u_i|^2\,dx\,d\tau.
\ee
By the same token, we also have 
\be\label{3.23}
-(\mu+\lambda)\int\beta''(v_i^\varepsilon)
(\operatorname{div}u^\varepsilon)\partial_i v_i^\varepsilon dxd\tau
 =-(\mu+\lambda)
 \int_s^t\int_{\mathbb{T}^{3}}
   \beta''(u_i) \operatorname{div}u~ \partial_i u_i\,dx\,d\tau.
\ee
Now, it remains to estimate the pressure term on the right-hand side of \eqref{3.14}. By direct calculation, we  notice that
\be\label{3.24}
 \begin{aligned}
 & \int_s^t\int_{\mathbb{T}^{3}} \beta''(v_i^\varepsilon)(\rho^\gamma)^\varepsilon\partial_i v_i^\varepsilon\,dx\,d\tau.
     - \int_s^t\int_{\mathbb{T}^{3}} \beta''(u_i)\rho^\gamma\partial_i u_i\,dx\,d\tau \\
 &= \int_s^t\int_{\mathbb{T}^{3}} [\beta''(v_i^\varepsilon)(\rho^\gamma)^\varepsilon-\beta''(u_i)\rho^\gamma]\partial_i v_i^\varepsilon\,dx\,d\tau \\
 &\quad+ \int_s^t\int_{\mathbb{T}^{3}} \beta''(u_i)\rho^\gamma(\partial_i v_i^\varepsilon-\partial_i u_i)\,dx\,d\tau. 
 \end{aligned}
\ee
On the one hand, the tripl inequality means that
\be\label{3.25}
 \begin{aligned}
 &\|\beta''(v_i^\varepsilon)(\rho^\gamma)^\varepsilon-\beta''(u_i)\rho^\gamma\|_{L^2(0,T;L^2(\mathbb{T}^{3}))}\\
\quad\le & \|\beta''\|_\infty\|(\rho^\gamma)^\varepsilon-\rho^\gamma\|_{L^2(0,T;L^2(\mathbb{T}^{3}))}
 +\|[\beta''(v_i^\varepsilon)-\beta''(u_i)]
 \rho^\gamma\|_{L^2(0,T;L^2(\mathbb{T}^{3}))}.
 \end{aligned}
\ee
Owing to $v_i^\varepsilon\rightarrow u_i $ a.e., we know that $\beta''(v_i^\varepsilon)\rightarrow\beta''(u_i) $ a.e.    By virtue of   the upper bound of the density and  $\beta''$, we conclude the  dominated convergence theorem 
that
\be\label{3.26}
\lim_{\varepsilon\rightarrow0}\|[\beta''(v_i^\varepsilon)-\beta''(u_i)]
\rho^\gamma\|_{L^2(0,T;L^2(\mathbb{T}^{3}))}=0,
\ee
whcih together with \eqref{3.25} gives 
\be\label{3.27}
\|\beta''(v_i^\varepsilon)(\rho^\gamma)^\varepsilon-\beta''(u_i)\rho^\gamma\|_{L^2(0,T;L^2(\mathbb{T}^{3}))}\rightarrow 0,~\text{as}~\varepsilon \to 0.
\ee
Then we are in a position to prove that 
 \be\label{3.28}\lim_{\varepsilon\to0}\int_s^t\int_{\mathbb{T}^{3}} \beta''(u_i)\rho^\gamma(\partial_i v_i^\varepsilon-\partial_i u_i)\,dx\,d\tau =0\ee
via $ \nabla v_i^\varepsilon\rightharpoonup\nabla u_i
 \quad\text{in }L^2(0,T;L^2(\mathbb{T}^{3})).$
Indeed, it follows from Lemma \ref{lem2.6} that 
\[
 \|\nabla v_i^\varepsilon\|_{L^2(0,T;L^2(\mathbb{T}^{3}))}
 \leq C\|\nabla u\|_{L^2(0,T;L^2(\mathbb{T}^{3}))}.
\]
This means  that there exists a subsequence $\varepsilon_k\to0$ such that
\[
 \nabla v_i^{\varepsilon_k}\rightharpoonup\nabla u_i
 \quad\text{in }L^2(0,T;L^2(\mathbb{T}^{3})).
\]
We further assert
\[
 \nabla v_i^\varepsilon\rightharpoonup\nabla u_i
 \quad\text{in }L^2(0,T;L^2(\mathbb{T}^{3})),
\]
and record the distributional identity
\[
 \lim_{\varepsilon\to0}
 \int_s^t\int_{\mathbb{T}^{3}}
   (\nabla v_i^\varepsilon-\nabla u_i)\cdot\phi\,dx\,d\tau
 =
 -\lim_{\varepsilon\to0}
 \int_s^t\int_{\mathbb{T}^{3}}
   (v_i^\varepsilon-u_i)\operatorname{div}\phi\,dx\,d\tau
 =0.
\]
Combining \eqref{3.27} and  \eqref{3.28}, we conclude that \be\label{3.29}
\lim_{\varepsilon\to0}\|\beta''(v_i^\varepsilon)(\rho^\gamma)^\varepsilon-\beta''(u_i)
\rho^\gamma\|_{L^2(0,T;L^2(\mathbb{T}^{3}))}=0.\ee
Hence, taking the limits in \eqref{3.14} and combining  \eqref{3.15}, \eqref{3.22},\eqref{3.23} and \eqref{3.29}, we have the desired result \eqref{3.1}. 

\underline{\bf Step 2: Truncation removal. }

Choose an even function $\chi\in C_c^\infty(\mathbb R)$ such that
$0\le\chi\le1$, $\chi=1$ on $[-1,1]$, and $\chi=0$ outside $[-2,2]$.
For $R>0$ define
\begin{equation}\label{3.30}
	\beta_R''(z)=\chi(z/R),\qquad
	\beta_R'(z)=\int_0^z\chi(y/R)\,dy,\qquad
	\beta_R(z)=\int_0^z\beta_R'(y)\,dy.
\end{equation}
For fixed $R$, these functions satisfy all conditions involving $\beta$ in  Proposition \ref{pro1}.
In particular $|\beta_R'|\le2R$, $|\beta_R''|\le1$, and integration by
parts gives
\begin{equation}	\label{3.31}
	\beta_R(z)-z\beta_R'(z)
	=-\int_0^z y\chi(y/R)\,dy,
	\qquad |\beta_R(z)-z\beta_R'(z)|\le2R^2,
\end{equation}
which further  yields
\begin{gather}	\label{3.32}
	0\le\beta_R(z)\le\tfrac12|z|^2,\qquad
	|\beta_R'(z)|\le|z|,\qquad 0\le\beta_R''(z)\le1,\nonumber\\
	|\beta_R'(z)-z|\le|z|\mathrm{1}_{\{|z|>R\}},\qquad
	|\beta_R''(z)-1|\le\mathrm{1}_{\{|z|>R\}}.
\end{gather}
Take $\beta=\beta_R$ in \eqref{3.1}, we arrive at 
\be\label{3.33}\ba
 &\int_{\mathbb{T}^{3}}\rho(t)\beta_R(u_i(t))\,dx
+\mu\int_s^t\!\!\int_{\mathbb{T}^{3}}\beta_R''(u_i)|\nabla u_i|^2\,dx\,d\tau\\
&\quad+(\mu+\lambda)\int_s^t\!\!\int_{\mathbb{T}^{3}}
\beta_R''(u_i)\partial_i u_i\,\operatorname{div}u
\,dx\,d\tau\\
=&\int_{\mathbb{T}^{3}}\rho(s)\beta_R(u_i(s))\,dx
+\int_s^t\!\!\int_{\mathbb{T}^{3}} \rho^\gamma\beta_R''(u_i)\partial_i u_i
\,dx\,d\tau .
\ea\ee
Next, we need  to take the limits  in \eqref{3.33} by letting $R\to \infty$. First, due to the evenness of $\beta_R$, $\beta_R(0)=0$, and $0\le\beta'_R(y)\le y$ for $y\ge0$, we know that 
\be\label{3.34}
\begin{aligned}
	0\le \frac{|z|^2}{2}-\beta_R(z)
	&=\int_0^{|z|}\bigl(y-\beta_R'(y)\bigr)\, dy\\
	&\le \int_0^{|z|}y\,\mathrm{1}_{\{y>R\}}\, dy
	=\frac{(|z|^2-R^2)_+}{2}
	\le \frac{|z|^2}{2}\,\mathrm{1}_{\{|z|>R\}} .
\end{aligned}
\ee
Thus, for  the endpoint energies, take $\tau=t$ or $s$, set $z=u_i(\tau,x)$ and  multiply by $\rho(\tau,x)$, we have 
\be\label{3.35}
\left\|\tfrac12\rho(\tau)|u_i(\tau)|^2
-\rho(\tau)\beta_R(u_i(\tau))\right\|_{L^1({\mathbb{T}^3})}
\le\frac12\int_{\{|u_i(\tau)|>R\}}\rho(\tau)|u_i(\tau)|^2\, dx
\rightarrow0, ~\text{as} ~R\to\infty,
\ee
where  the dominated convergence theorem has been used.

For the first viscosity term on the left-hand side of \eqref{3.33}, in light of \eqref{3.32}, we obtain 
\[
\Big|\beta_R''(u_i)|\nabla u_i|^2-|\nabla u_i|^2\Big|
\le |\nabla u_i|^2\, 1_{\{|u_i|>R\}} ,
\]
which combining  $|\nabla u_i|^2\in L^1_tL^1_x$ and summing over  $i$ gives
\be\label{3.36}
\mu\sum_{i=1}^3\int_s^t\!\!\int_{\mathbb{T}^{3}}\beta_R''(u_i)|\nabla u_i|^2\,dx\,d\tau \rightarrow \mu\int_s^t\!\!\int_{\mathbb{T}^{3}}|\nabla u|^2\,dx\,d\tau, ~\text{as}~ R\to \infty.
\ee
Likewise, since
\[
|(\beta_R''(u_i)-1)(\operatorname{div}u)\partial_i u_i|
\le|\operatorname{div}u|\,|\partial_i u_i|\, 1_{\{|u_i|>R\}} .
\]
Both derivatives belong to $L^2_tL^2_x$, so their product is integrable. Applying the dominated convergence theorem again and summing over $i$  gives 
\be\label{3.37}
(\mu+\lambda)\sum_{i=1}^3\int_s^t\!\!\int_{\mathbb{T}^{3}}
\beta_R''(u_i)\partial_i u_i\,\operatorname{div}u
\,dx\,d\tau\rightarrow (\mu+\lambda)\int_s^t\!\!\int_{\mathbb{T}^{3}}
\,|\operatorname{div}u|^2
\,dx\,d\tau, ~\text{as}~ R\to \infty.
\ee
Now, it suffices to estimate the limit of  the pressure term by taking $R\to \infty$. 

\underline{\textbf{Step 3: Recover the kinetic energy. }} 

Since $\rho^\gamma,\partial_i u_i\in L^2_tL^2_x$ and \eqref{3.32}, we have 
\[
|(\beta_R''(u_i)-1)\rho^\gamma\partial_i u_i|
\le\rho^\gamma|\partial_i u_i|\, 1_{\{|u_i|>R\}},
\]
which together with the dominated convergence theorem gives 
\be\label{3.38v}
\sum_{i=1}^3\int_s^t\!\!\int_{\mathbb{T}^{3}} \rho^\gamma\beta_R''(u_i)\partial_i u_i
\,dx\,d\tau  \rightarrow \int_s^t\!\!\int_{\mathbb{T}^{3}} \rho^\gamma \s u
\,dx\,d\tau , ~\text{as}~ R\to \infty.
\ee
Hence, combining \eqref{3.33}-\eqref{3.38v} gives, for every $0\le s\le t\le T$,
$$
	\begin{aligned}
		&\frac12\int_{\mathbb{T}^{3}}\rho(t)|u(t)|^2\,dx
		+\int_s^t\!\!\int_{\mathbb{T}^{3}}
		\big[\mu|\nabla u|^2+(\mu+\lambda)|\operatorname{div}u|^2\big]
		\,dx\,d\tau\\
		&=\frac12\int_{\mathbb{T}^{3}}\rho(s)|u(s)|^2\,dx
		+\int_s^t\!\!\int_{\mathbb{T}^{3}} \rho^\gamma\operatorname{div}u
		\,dx\,d\tau.
	\end{aligned}
$$
Then, the proof of this proposition is completed.
\end{proof}
In order to obtain the energy identity, one still needs to derive the internal energy   and eliminate the pressure component on the right-hand side of \eqref{3.39} in the kinetic energy equality. To this end, we need the following proposition. 

\begin{prop}\label{pro2}
	Let $(\rho,u)$ be a finite-energy weak solution on $\mathbb T^3$. 
	In particular $0< \underline\rho\le\rho\le\overline\rho<\infty$ almost everywhere and $\rho\in C_{w}(0,T;L^{2}(\mathbb{T}^{3}))$.
	Let $b\in C^1(\mathbb R)$. 
	Let $\beta\in C^1(\mathbb R)$ satisfy
	\begin{equation}\label{3.38}
		b(\cdot)
		b'(\cdot), r\mapsto rb'(r)-b(r) 
		\quad\text{are bounded on } [\underline\rho,\overline\rho].
			\end{equation}
	Then for any  $0\le s\le t\le T$, there holds
	\begin{equation}\label{3.39}
		\int_{\mathbb T^3} b(\rho(t))\, dx-\int_{\mathbb T^3} b(\rho(s))\, dx
		=-\int_s^t\!\!\int_{\mathbb T^3} [\rho b'(\rho)-b(\rho)]\operatorname{div}u
		\, dx  d\tau . 
	\end{equation}
\end{prop}
\begin{proof}

Mollifying the mass equation in spatial direction, we discover that
\[
 \partial_t\rho^\varepsilon=- \operatorname{div}(\rho u) ^\varepsilon,
\]
which turns out that
\be\label{3.40}
 \partial_t\rho^\varepsilon+\operatorname{div}(u\rho^\varepsilon)
 =\operatorname{div}(u\rho^\varepsilon)-(\operatorname{div}(\rho u))^\varepsilon .
\ee
Fix $\varepsilon>0$, since $\rho u\in L^2((0,T)\times\mathbb T^3)$, we conclude by $\partial_t\rho^\varepsilon=- \operatorname{div}(\rho u) ^\varepsilon$ that 
$\partial_t\rho^\varepsilon\in L^2((0,T)\times\mathbb T^3)$, 
which  guarantees the chain rule for Sobolev functions.
 Multiplying both sides of \eqref{3.40} by $b'(\rho^\varepsilon)$, we arrive at
\be\label{3.41}
 \begin{aligned}
  \partial_t b(\rho^\varepsilon)
   +b'(\rho^\varepsilon)\operatorname{div}(u\rho^\varepsilon) =b'(\rho^\varepsilon)
   \big[\operatorname{div}(u\rho^\varepsilon)
          -(\operatorname{div}(\rho u))^\varepsilon\big].
 \end{aligned}
\ee
For the second term on the left-hand side of \eqref{3.41}, by the spatial chain rule, we know that
\[
 \begin{aligned}
 &b'(\rho^\varepsilon)\operatorname{div}(u\rho^\varepsilon)\\
 &=b'(\rho^\varepsilon)u\cdot\nabla\rho^\varepsilon
      +\rho^\varepsilon b'(\rho^\varepsilon)\operatorname{div}u\\
 &=u\cdot\nabla b(\rho^\varepsilon)
      +\rho^\varepsilon b'(\rho^\varepsilon)\operatorname{div}u\\
 &=\operatorname{div}\big(b(\rho^\varepsilon)u\big)
      -b(\rho^\varepsilon)\operatorname{div}u
      +\rho^\varepsilon b'(\rho^\varepsilon)\operatorname{div}u .
 \end{aligned}
\]
Substituting  this into \eqref{3.41} and integrating the resulting equation over $(s,t)\times \mathbb{T}^3$, we discover
\begin{equation}\label{3.42}
 \begin{aligned}
 &\int_{\mathbb T^3} b(\rho^\varepsilon(t))\, dx-\int_{\mathbb T^3} b(\rho^\varepsilon(s))\, dx  +\int_s^t\!\!\int_{\mathbb T^3}\operatorname{div}(b(\rho^\varepsilon)u) dxd\tau\\
 & +\int_s^t\!\!\int_{\mathbb T^3}[\rho^\varepsilon b'(\rho^\varepsilon)-b(\rho^\varepsilon)]\operatorname{div}u ~ dxd\tau
 =\int_s^t\!\!\int_{\mathbb T^3}b'(\rho^\varepsilon)[\operatorname{div}(u\rho^\varepsilon)
              -(\operatorname{div}(\rho u))^\varepsilon] \,dxd\tau. 
 \end{aligned}
  \end{equation}
Next, we pass the limits in \eqref{3.42}. First, due to $\rho\in C_{w}([0,T];L^{2}(\mathbb{T}^{3}))$, for each $\tau\in[0,T]$, we have 
\be
\lim_{\varepsilon\rightarrow0}
\|\rho^\varepsilon(\tau)-\rho(\tau)\|_{L^2(\mathbb T^3)}=0
\ee
which turns out that, as $\varepsilon \rightarrow0$,
 \[
 \begin{aligned}
 &\|b(\rho^\varepsilon(\tau))-b(\rho(\tau))\|_{L^1(\mathbb T^3)}\\
 &\le |\mathbb T^3|^{1/2}\sup_{\underline\rho\le r\le\overline\rho}|b'(r)|\,\|\rho^\varepsilon(\tau)-\rho(\tau)\|_{L^2(\mathbb T^3)}
 \rightarrow0 .
 \end{aligned}
\] 
  Consequently, we see that
 \be \label{3.44}
 \int_{\mathbb T^3} b(\rho^\varepsilon(t))\, dx-\int_{\mathbb T^3} b(\rho^\varepsilon(s))\, dx =
  \int_{\mathbb T^3} b(\rho (t))\, dx-\int_{\mathbb T^3} b(\rho (s))\, dx
  \ee
 By the mean value theorem, we infer that
$$
 \|b(\rho^\varepsilon)-b(\rho)\|_{L^2((0,T)\times\mathbb T^3)}
 \le\sup_{\underline\rho\le r\le\overline\rho}|b'(r)|\,\|\rho^\varepsilon-\rho\|_{L^2((0,T)\times\mathbb T^3)},
$$
which together with $\rho\in L^2((0,T)\times\mathbb T^3)$ leads to
\be\label{3.45}\lim_{\varepsilon\rightarrow0}\|b(\rho^\varepsilon)-b(\rho)\|_{L^2((0,T)\times\mathbb T^3)}=0
\ee 
In view of the H\"older inequality, we discover that
\[
 \|b(\rho^\varepsilon)u-b(\rho)u\|_{L^1((0,T)\times\mathbb T^3)}
 \le\|b(\rho^\varepsilon)-b(\rho)\|_{L^2((0,T)\times\mathbb T^3)}\|u\|_{L^2((0,T)\times\mathbb T^3)}.
\]
which together with \eqref{3.45} means that
$\operatorname{div}( b(\rho^\varepsilon)u)\to\operatorname{div}(b(\rho)u)$ in the  distributions.

For the fourth  term of left hand side of \eqref{3.42}, thanks to the H\"older inequality, we obtain
\[
 \begin{aligned}
 &\|\big[\rho^\varepsilon b'(\rho^\varepsilon)-b(\rho^\varepsilon)\big]\operatorname{div}u
     -\big[\rho b'(\rho)-b(\rho)\big]\operatorname{div}u\|_{L^1((0,T)\times\mathbb T^3)}\\
 &\le \|[\rho^\varepsilon b'(\rho^\varepsilon)-b(\rho^\varepsilon)]
                -[\rho b'(\rho)-b(\rho)]\|_{L^2((0,T)\times\mathbb T^3)}
       \|\operatorname{div}u\|_{L^2((0,T)\times\mathbb T^3)}.
 \end{aligned}
\]
It is clear that
\[
 \begin{aligned}
 &\|[\rho^\varepsilon b'(\rho^\varepsilon)-b(\rho^\varepsilon)]
                -[\rho b'(\rho)-b(\rho)]\|_{L^2((0,T)\times\mathbb T^3)}\\
 &\le \sup_{\underline\rho\le r\le\overline\rho}|b'(r)|\,\|\rho^\varepsilon-\rho\|_{L^2((0,T)\times\mathbb T^3)}\\
 &\qquad +\overline\rho\,\|b'(\rho^\varepsilon)-b'(\rho)\|_{L^2((0,T)\times\mathbb T^3)}\\
 &\qquad +\|b(\rho^\varepsilon)-b(\rho)\|_{L^2((0,T)\times\mathbb T^3)}.
 \end{aligned}
\]
Using $\rho\in L^2((0,T)\times\mathbb T^3)$ and \eqref{3.45}, it is enough to show
\be\label{3.46}
\|b'(\rho^\varepsilon)-b'(\rho)\|_{L^2((0,T)\times\mathbb T^3)}\to 0, ~\text{as} ~\varepsilon \to0.\ee
To this end, owing to $ \rho^\varepsilon\to\rho$  a.e. on $(0,T)\times\mathbb T^3$, we conclude by continuity of $b'$ that
$b'(\rho^\varepsilon)\to b'(\rho)$ almost everywhere. 
Moreover,
\[
 |b'(\rho^\varepsilon)-b'(\rho)|^2
 \le 4(\sup_{\underline\rho\le r\le\overline\rho}|b'(r)|)^2\in L^1((0,T)\times\mathbb T^3).
\]
Then combining  $|(0,T)\times\mathbb T^3|<\infty$ and the dominated convergence theorem, we obtain \eqref{3.46}. Hence,  we infer that
\be\label{3.47} \lim_{\varepsilon\rightarrow0}\|\big[\rho^\varepsilon b'(\rho^\varepsilon)-b(\rho^\varepsilon)\big]\operatorname{div}u
     -\big[\rho b'(\rho)-b(\rho)\big]\operatorname{div}u\|_{L^1((0,T)\times\mathbb T^3)}=0.\ee
 To pass the limits in the term on the right-hand side of \eqref{3.42}, by the H\"older inequality, we derive that    
\[
 \begin{aligned}
 &\|b'(\rho^\varepsilon)
     [\operatorname{div}(u\rho^\varepsilon)-(\operatorname{div}(\rho u))^\varepsilon]\|_{L^1((0,T)\times\mathbb T^3)}\\
 &\le\sup_{\underline\rho\le r\le\overline\rho}|b'(r)|\,
     \|\operatorname{div}(u\rho^\varepsilon)-(\operatorname{div}(\rho u))^\varepsilon\|_{L^1((0,T)\times\mathbb T^3)},
 \end{aligned}
\]     
which together with $\rho \in L^2_tL^2_x$, $u\in L^2_TH^1_x$ and lemma \ref{pLionssapce} that 
$$ \lim_{\varepsilon\rightarrow0}
     \|\operatorname{div}(u\rho^\varepsilon)-(\operatorname{div}(\rho u))^\varepsilon\|_{L^1((0,T)\times\mathbb T^3)}=0,
     $$
from which it further  yields that 
      \be \lim_{\varepsilon\rightarrow0}
     \|b'(\rho^\varepsilon)
     [\operatorname{div}(u\rho^\varepsilon)-(\operatorname{div}(\rho u))^\varepsilon]\|_{L^1((0,T)\times\mathbb T^3)}=0.\ee
At this stage, passing to the limit of $\varepsilon$ in \eqref{3.42}, we get \eqref{3.39}. Thus, we complete the proof of this proposition.
\end{proof}
 Now, based on the proposition \ref{pro1} and proposition \ref{pro2}, we are ready to prove the Theorem \ref{the1.1}.
 \begin{proof}[Proof of Theorem \ref{the1.1}]
 	
 Before going further, we set
\[
 S(s)=
 \begin{cases}
 0,&s\le0,\\[2pt]
 \dfrac{\exp(-1/s)}{\exp(-1/s)+\exp(-1/(1-s))},&0<s<1,\\[2pt]
 1,&s\ge1 .
 \end{cases}
\]
We define
\[
 b(r)=
 \begin{cases}
 0,&r<0,\\[2pt]
 \dfrac{r^\gamma}{\gamma-1}\,S\!\left(3-\dfrac r{\overline\rho}\right),&r\ge0 .
 \end{cases}
\]
 From $\gamma>1$, we see that $b'(0)=\lim_{r\rightarrow0}r^{\gamma-1}/(\gamma-1)=0$ and  $b\in C_c^1(\mathbb R)$. It is straightforward to verify 
\[
 b'(r)=\frac{\gamma r^{\gamma-1}}{\gamma-1},\qquad
 r b'(r)-b(r)
 =\frac{\gamma r^\gamma-r^\gamma}{\gamma-1}=r^\gamma
 \qquad (0\le r\le\overline\rho).
\]
Plugging  $b$ into \eqref{3.39},  for every $0\le s\le t\le T$, we end up with
\begin{equation}\label{3.49}
 \int_{\mathbb T^3}\frac{\rho(t)^\gamma}{\gamma-1}\, dx
 -\int_{\mathbb T^3}\frac{\rho(s)^\gamma}{\gamma-1}\, dx
 =-\int_s^t\!\!\int_{\mathbb T^3} \rho^\gamma\operatorname{div}u
                    \, dx\, d\tau.
\end{equation}
 Combining \eqref{3.49} and \eqref{3.4} in Proposition \ref{pro1}, we arrive at
\be\label{3.50}
 \begin{aligned}
 &\int_{\mathbb T^3}\left(\tfrac12\rho|u|^2+\tfrac{\rho^\gamma}{\gamma-1}\right)(t)\, dx
 +\int_s^t\!\!\int_{\mathbb T^3}
  \big[\mu|\nabla u|^2+(\mu+\lambda)|\operatorname{div}u|^2\big]\, dx\, d\tau\\
=&\int_{\mathbb T^3}\left(\tfrac12\rho|u|^2+\tfrac{\rho^\gamma}{\gamma-1}\right)(s)\, dx .
 \end{aligned}
\ee
Then, we complete the proof of Theorem \ref{the1.1}.
\end{proof}

\section{Energy identity of compressible Navier-Stokes equations in the presence of vacuum}
\label{sec4}

 In this section, we are devoted to the proof of the energy identity of compressible Navier-Stokes equations with the density allowing vacuum. Unlike the vacuum-free case, due to the degeneracy of the equations, mollification only in the spatial direction and the test function $\frac{(\rho u)^\varepsilon}{\rho^\varepsilon}$ are no longer suitable. Hence, in this section, we mollify the equations in both time and space.

Before proceeding any  further, according to Poincar\'e inequality in Lemma \ref{lem2.7}, we notice that
\begin{equation} \label{4.1}
 \|u(t)\|_{L^2(\mathbb T^3)}
 \le C\bigl(\|\sqrt{\rho}\,u(t)\|_{L^2(\mathbb T^3)}+\|\nabla u(t)\|_{L^2(\mathbb T^3)}\bigr).
\end{equation}
which means 
\begin{equation} \label{4.2}
 u\in L^2(0,T;H^1(\mathbb T^3))
       \subset L^2(0,T;L^6(\mathbb T^3)).
\end{equation}

Next, we derive the  componentwise renormalized identity for the kicnet energy via the renormalization skills.
\begin{prop}\label{pro3}
	Let $(\rho,u)$ be a finite-energy weak solution on $\mathbb T^3$ satisfying Theorem \ref{the1.3}'s hypotheses.
	In particular $0\le\rho\le\overline\rho<\infty$ and $\partial_t\rho\in L^2(0,T;L^{6/5}(\mathbb T^3))$.
	Fix $i\in\{1,2,3\}$ with no summation over $i$. Take $\psi\in C_c^\infty(0,T)$ and $\beta\in C^2(\mathbb R)$ satisfying
	\[
	\beta(0)=\beta'(0)=0,\qquad
	\beta',\beta''\in L^\infty(\mathbb R).
	\]
	Then there holds the follwing  renormalized identity for the $i$th velocity component
	\begin{equation}	\label{4.4}
		\begin{aligned}
			&-\int_0^T\psi'(t)\int_{\mathbb T^3}\rho\,\beta(u_i)\, dx\, dt +\int_0^T\psi(t)\int_{\mathbb T^3}\beta''(u_i)
			\left[\mu|\nabla u_i|^2
			+(\lambda+\mu)(\operatorname{div}u)\partial_i u_i\right]\, dx dt\\
			&=\int_0^T\psi(t)\int_{\mathbb T^3}\rho^\gamma\beta''(u_i)\partial_i u_i\, dx dt .
		\end{aligned}
	\end{equation}
	Furthermore, there holds the following kicnet energy identity
	\begin{equation}\label{4.3-1}
		\begin{aligned}
			&-\int_0^T\psi'\int_{\mathbb T^3}\frac12\rho|u|^2\, dx\, dt  +\int_0^T\psi\int_{\mathbb T^3}
			\left[\mu|\nabla u|^2+(\lambda+\mu)|\operatorname{div}u|^2\right]\, dx\, dt\\
			=&\int_0^T\psi\int_{\mathbb T^3}\rho^\gamma\operatorname{div}u\, dx\, dt .
		\end{aligned}
	\end{equation}
\end{prop}

\begin{proof}

\noindent\textbf{Step 1. Renormalization.}

First, taking advantage of the H\"older inequality together with \eqref{4.2}, we arrive at
\be\label{4.3}
\begin{aligned}
	\|\rho u\cdot\nabla u_i\|_{L^1((0,T)\times\mathbb T^3)}
	&\le \|\rho\|_{L^\infty((0,T)\times\mathbb T^3)}\|u\|_{L^2((0,T)\times\mathbb T^3)}\|\nabla u_i\|_{L^2((0,T)\times\mathbb T^3)},\\
	\|\partial_t\rho\,u_i\|_{L^1((0,T)\times\mathbb T^3)}
	&\le \|\partial_t\rho\|_{L^2(0,T;L^{6/5}(\mathbb T^3))}
	\|u_i\|_{L^2(0,T;L^6(\mathbb T^3))},
\end{aligned}
\ee
which combining the mass equation means 
\begin{equation} \label{4.5}
 \operatorname{div}(\rho u\,u_i)
 =\rho u\cdot\nabla u_i-\partial_t\rho\,u_i
\end{equation}
hold in distributions. As a consequence, we reformulate the velocity component equation as
\begin{equation} \nonumber
 \partial_t(\rho u_i)-\partial_t\rho\,u_i+\rho u\cdot\nabla u_i
 =\mu\Delta u_i+(\lambda+\mu)\partial_i\operatorname{div}u
       -\partial_i(\rho^\gamma).
\end{equation}
Then, mollifying the above equation in both time and space yields
\begin{equation}\label{4.6}
\begin{aligned}
 &\rho\,\partial_tu_i^\varepsilon  +(\rho u\cdot\nabla u_i)^\varepsilon \\
=&\mu\Delta u_i^\varepsilon  +(\lambda+\mu)\partial_i\operatorname{div}u^\varepsilon  -\partial_i(\rho^\gamma)^\varepsilon  -[ \partial_t(\rho u_i)^\varepsilon-(u_i\partial_t\rho)^\varepsilon-\rho\,\partial_tu_i^\varepsilon].
\end{aligned}
\end{equation}
For any   $\psi\in C_c^\infty(0,T)$ and $\beta\in C^2(\mathbb R)$ satisfying
\[
\beta(0)=\beta'(0)=0,\qquad
\beta',\beta''\in L^\infty(\mathbb R),
\]multiply each term of \eqref{4.6} by $\Phi_\varepsilon=\psi\beta'(u_i^\varepsilon)$ and integrate the resulting equation over $(0,T)\times\mathbb T^3$, we observe that
\begin{equation} \label{4.7}
 \begin{aligned}
 &  \int_0^T\psi\int_{\mathbb T^3}\rho\,\partial_tu_i^\varepsilon\,\beta'(u_i^\varepsilon)\, dx\, dt +\int_0^T\psi\int_{\mathbb T^3}(\rho u\cdot\nabla u_i)^\varepsilon\beta'(u_i^\varepsilon)\, dx\, dt\\ &+\mu\int_0^T\psi\int_{\mathbb T^3}\beta''(u_i^\varepsilon)|\nabla u_i^\varepsilon|^2\, dx\, dt  +(\lambda+\mu)\int_0^T\psi\int_{\mathbb T^3}\beta''(u_i^\varepsilon)
               (\operatorname{div}u^\varepsilon)\partial_i u_i^\varepsilon\, dx\, dt    \\
=&\int_0^T\psi\int_{\mathbb T^3}(\rho^\gamma)^\varepsilon\beta''(u_i^\varepsilon)\partial_i u_i^\varepsilon\, dx\, dt  -\int_0^T\!\!\int_{\mathbb T^3} [ \partial_t(\rho u_i)^\varepsilon-(u_i\partial_t\rho)^\varepsilon-\rho\,\partial_tu_i^\varepsilon]\Phi_\varepsilon\, dx\, dt   .  
 \end{aligned}
\end{equation}
By integration by parts, we see that
\begin{equation} \label{4.8}
\begin{aligned}
  \int_0^T\psi\int_{\mathbb T^3}\rho\,\partial_tu_i^\varepsilon\,\beta'(u_i^\varepsilon)\, dx\, dt =-\int_0^T\psi'\int_{\mathbb T^3}\rho\,\beta(u_i^\varepsilon)\, dx\, dt -\int_0^T\psi\int_{\mathbb T^3}\partial_t\rho\,\beta(u_i^\varepsilon)\, dx\, dt.
\end{aligned}
\end{equation}
Consequently, we rewrite \eqref{4.7} as
\begin{equation} \label{4.9}
 \begin{aligned}
 &-\int_0^T\psi'\int_{\mathbb T^3}\rho\beta(u_i^\varepsilon)\, dx\, dt  -\int_0^T\psi\int_{\mathbb T^3}\partial_t\rho\,\beta(u_i^\varepsilon)\, dx\, dt  +\int_0^T\psi\int_{\mathbb T^3}(\rho u\cdot\nabla u_i)^\varepsilon\beta'(u_i^\varepsilon)\, dx\, dt\\ &+\mu\int_0^T\psi\int_{\mathbb T^3}\beta''(u_i^\varepsilon)|\nabla u_i^\varepsilon|^2\, dx\, dt  +(\lambda+\mu)\int_0^T\psi\int_{\mathbb T^3}\beta''(u_i^\varepsilon)
               (\operatorname{div}u^\varepsilon)\partial_i u_i^\varepsilon\, dx\, dt    \\
=&\int_0^T\psi\int_{\mathbb T^3}(\rho^\gamma)^\varepsilon\beta''(u_i^\varepsilon)\partial_i u_i^\varepsilon\, dx\, dt  -\int_0^T\!\!\int_{\mathbb T^3} [ \partial_t(\rho u_i)^\varepsilon-(u_i\partial_t\rho)^\varepsilon-\rho\,\partial_tu_i^\varepsilon]\Phi_\varepsilon\, dx\, dt.  
 \end{aligned}
\end{equation}
Next, we will show the convergence of every term in \eqref{4.9}.

For the first term on the left-hand side  of \eqref{4.9}, in view of the mean theorem, we see that
\[
 \|\rho[\beta(u_i^\varepsilon)-\beta(u_i)]\|_{L^2((0,T)\times\mathbb T^3)}
 \le\overline\rho\,\|\beta'\|_{L^\infty(\mathbb R)}\|u_i^\varepsilon-u_i\|_{L^2((0,T)\times\mathbb T^3)}\to 0,~\text{as}~\varepsilon \to0.
\]
Consequently, for $\psi^\prime\in L^2((0,T)\times\mathbb T^3)$, we conclude by 
$u\in L^2((0,T)\times\mathbb T^3)$ in \eqref{4.2} that
\be\label{4.10}
\begin{aligned}
 &\lim_{\varepsilon\rightarrow0}-\int_0^T\psi'\int_{\mathbb T^3}\rho\beta(u_i^\varepsilon)\, dx\, dt =-\int_0^T\psi'\int_{\mathbb T^3}\rho\beta(u_i)\, dx\, dt .
\end{aligned}
\ee
For the second term on the left-hand side  of \eqref{4.9}, we apply the Minkowski inequality and the  H\"older inequality to get
\[
 \begin{aligned}
 &\|(\partial_t\rho)[\beta(u_i^\varepsilon)-\beta(u_i)]\|_{L^1((0,T)\times\mathbb T^3)}\\
\le&\int_0^T\|\partial_t\rho(t)\|_{L^{6/5}(\mathbb T^3)}\|\beta(u_i^\varepsilon(t))-\beta(u_i(t))\|_{L^6(\mathbb T^3)}\, dt\\
\le&\|\partial_t\rho\|_{L^2(0,T;L^{6/5}(\mathbb T^3))}\|\beta'\|_{L^\infty(\mathbb R)}
             \|u_i^\varepsilon-u_i\|_{L^2(0,T;L^6(\mathbb T^3))}\to 0,~\text{as}~\varepsilon \to0.
 \end{aligned}
\]
Applying the boundness of $\psi$ and  the dominated convergence theorem, we remark that
\be\label{4.11}
\begin{aligned}
- \lim_{\varepsilon\rightarrow0}\int_0^T\psi\int_{\mathbb T^3}\partial_t\rho\,\beta(u_i^\varepsilon)\, dx\, dt=-\int_0^T\psi\int_{\mathbb T^3}\partial_t\rho\,\beta(u_i)\, dx\, dt .
\end{aligned}
\ee
Regarding the third term on the left-hand side of \eqref{4.9},  triangle inequality helps us to obtain 
\be\label{4.12}
\begin{aligned}
 &\|(\rho u\cdot\nabla u_i)^\varepsilon\beta'(u_i^\varepsilon)
                -(\rho u\cdot\nabla u_i)\beta'(u_i)\|_{L^1((0,T)\times\mathbb T^3)}\\
\le&\|\beta'\|_{L^\infty(\mathbb R)}
           \|(\rho u\cdot\nabla u_i)^\varepsilon-\rho u\cdot\nabla u_i\|_{L^1((0,T)\times\mathbb T^3)}\\
 &\quad+\int_0^T\!\!\int_{\mathbb T^3}|\rho u\cdot\nabla u_i|
                   |\beta'(u_i^\varepsilon)-\beta'(u_i)|\, dx\, dt.
\end{aligned}
\ee
On the one hand, with the help of $\rho u\cdot\nabla u_i\in L^1(I\times\mathbb T^3)$ in \eqref{4.4}, we have
\be\label{4.13}
\lim_{\varepsilon\rightarrow0}\|(\rho u\cdot\nabla u_i)^\varepsilon-\rho u\cdot\nabla u_i\|_{L^1((0,T)\times\mathbb T^3)}=0.
\ee
On the other hand, we deduce from the boundness of $\beta^{''}$ that
\be\nonumber
\int_0^T\!\!\int_{\mathbb T^3}|\rho u\cdot\nabla u_i|
                   |\beta'(u_i^\varepsilon)-\beta'(u_i)|\, dx\, dt\leq 2\|\beta''\|_{L^\infty(\mathbb R)}\int_0^T\!\!\int_{\mathbb T^3}|\rho u\cdot\nabla u_i|
                   \, dx\, dt.
                   \ee
Since $u_i^\varepsilon\rightarrow u_i$ as $\varepsilon\rightarrow0$ a.e. on $(0,T)\times\mathbb T^3$, we derive from the continuity of $\beta'$ that 
$\beta^{'}(u_i^\varepsilon)\rightarrow \beta^{'}(u_i)$ as $\varepsilon\rightarrow0$ a.e. By virtue of the dominated convergence  theorem, we get
\be\label{4.14}
\lim_{\varepsilon\rightarrow0}\int_0^T\!\!\int_{\mathbb T^3}|\rho u\cdot\nabla u_i|
                   |\beta'(u_i^\varepsilon)-\beta'(u_i)|\, dx\, dt=0.\ee
A combination of \eqref{4.13} and \eqref{4.14}, we discover that
\be\label{4.15}
 \begin{aligned}
   \lim_{\varepsilon\rightarrow0}\int_0^T\psi\int_{\mathbb T^3}(\rho u\cdot\nabla u_i)^\varepsilon\beta'(u_i^\varepsilon)\, dx\, dt 
 &=\int_0^T\psi\int_{\mathbb T^3}(\rho u\cdot\nabla u_i)\beta'(u_i)\, dx\, dt\\
   &=\int_0^T\psi\int_{\mathbb T^3}\rho u\cdot\nabla\beta(u_i)\, dx\, dt .
 \end{aligned}
\ee 
For  the first viscous term, a direct calculation gives 
\be\label{4.16}
 \begin{aligned}
 & \beta''(u_i^\varepsilon)|\nabla u_i^\varepsilon|^2-\beta''(u_i)|\nabla u_i|^2\\
= &\beta''(u_i^\varepsilon)(|\nabla u_i^\varepsilon|^2-|\nabla u_i|^2) + [\beta''(u_i^\varepsilon)-\beta''(u_i)]|\nabla u_i|^2 .
 \end{aligned}
\ee
According to the bound of $ \beta^{\prime\prime} $ and $\nabla u \in L^2((0,T)\times\mathbb T^3)$, we obtain
\be\label{4.17}
\lim_{\varepsilon\rightarrow0}\int_0^T\!\!\int_{\mathbb T^3}
\beta''(u_i^\varepsilon)(|\nabla u_i^\varepsilon|^2-|\nabla u_i|^2)
\, dx\, dt=0.
\ee
A slight modification the derivation of \eqref{4.14}, we infer that
\be\label{4.18}
\lim_{\varepsilon\rightarrow0}\int_0^T\!\!\int_{\mathbb T^3}[\beta''(u_i^\varepsilon)-\beta''(u_i)]|\nabla u_i|^2\, dx\, dt=0,\ee
where $\nabla u \in L^2((0,T)\times\mathbb T^3)$ was used.\\
Combining \eqref{4.16}, \eqref{4.17} and \eqref{4.18} with the dominated convergence theorem, we have 
\be\label{4.19}
\begin{aligned}
 &\lim_{\varepsilon\rightarrow0}\mu\int_0^T\psi\int_{\mathbb T^3}\beta''(u_i^\varepsilon)|\nabla u_i^\varepsilon|^2\, dx\, dt=\mu\int_0^T\psi\int_{\mathbb T^3}\beta''(u_i)|\nabla u_i|^2\, dx\, dt .
\end{aligned}
\ee
By the same token, we also obtain 
\be\label{4.20}
 \begin{aligned}
 &\lim_{\varepsilon\rightarrow0}(\mu+\lambda)\int_0^T\psi\int_{\mathbb T^3}\beta''(u_i^\varepsilon)
             (\operatorname{div}u^\varepsilon)\partial_i u_i^\varepsilon\, dx\, dt\\
             =&(\mu+\lambda )\int_0^T\psi\int_{\mathbb T^3}\beta''(u_i)
             (\operatorname{div}u)\partial_i u_i\, dx\, dt .
 \end{aligned}
\ee
Regarding the pressure term on the right-hand side of \eqref{4.9}, a routine computation yields that
\be\ba\label{4.21}
&(\rho^\gamma)^\varepsilon\beta''(u_i^\varepsilon)\partial_i u_i^\varepsilon-\rho^\gamma \beta''(u_i )\partial_i u_i 
\\=&(\rho^\gamma)^\varepsilon\beta''(u_i^\varepsilon)\partial_i u_i^\varepsilon-\rho^\gamma \beta''(u_i^\varepsilon)\partial_i u_i +\rho^\gamma \beta''(u_i^\varepsilon)\partial_i u_i -\rho^\gamma \beta''(u_i )\partial_i u_i 
\\=&\beta''(u_i^\varepsilon)[(\rho^\gamma)^\varepsilon\partial_i u_i^\varepsilon-\rho^\gamma  \partial_i u_i ] +\rho^\gamma\partial_i u_i[ \beta''(u_i^\varepsilon)  - \beta''(u_i )]. \ea\ee
Along the same line of \eqref{4.18}, we see that
\be\label{4.22}
\lim_{\varepsilon\rightarrow0}\int_0^T\!\!\int_{\mathbb T^3} \rho^\gamma\partial_i u_i[ \beta''(u_i^\varepsilon)  - \beta''(u_i )] 
 dx\, dt=0.\ee
where we have used $\rho^\gamma,\nabla u \in L^2((0,T)\times\mathbb T^3)$ and the bound of $\beta^{''}$.\\
Moreover, thanks to the bound of $\beta''$ and $\rho^\gamma,\nabla u \in L^2(I\times\mathbb T^3)$ again, we observe that
\be\label{4.23}
\lim_{\varepsilon\rightarrow0}\int_0^T\!\!\int_{\mathbb T^3}
\beta''(u_i^\varepsilon)[(\rho^\gamma)^\varepsilon\partial_i u_i^\varepsilon-(\rho^\gamma)  \partial_i u_i ]
\, dx\, dt=0
\ee
Consequently, it follows from \eqref{4.22}-\eqref{4.23} that
\be\label{4.24}
 \begin{aligned}
 &\lim_{\varepsilon\rightarrow0}\int_0^T\psi\int_{\mathbb T^3}(\rho^\gamma)^\varepsilon\beta''(u_i^\varepsilon)\partial_i u_i^\varepsilon\, dx\, dt=\int_0^T\psi\int_{\mathbb T^3}\rho^\gamma\beta''(u_i)\partial_i u_i\, dx\, dt .
 \end{aligned}
\ee
 Then, it remains to estimate the last term on the right-hand side of \eqref{4.9}.  To this end, using he chain rule, it yields  $\nabla\Phi_\varepsilon=\psi\beta''(u_i^\varepsilon)\nabla u_i^\varepsilon$. By contraction of convolution, we have 
\be\label{4.25}
\begin{gathered}
 \|\Phi_\varepsilon\|_{L^\infty((0,T)\times\mathbb T^3)}\le\|\psi\|_{L^\infty(0,T)}\|\beta'\|_{L^\infty(\mathbb R)},\\
 \|\nabla\Phi_\varepsilon\|_{L^2((0,T)\times\mathbb T^3)}\le
 \|\psi\|_{L^\infty(0,T)}\|\beta''\|_{L^\infty(\mathbb R)}\|\nabla u_i\|_{L^2((0,T)\times\mathbb T^3)},
\end{gathered}
\ee
and 
\be\label{4.26}\ba
\|\Phi_\varepsilon\|_{L^2(I;H^1(\mathbb T^3))}
&\le |I\times\mathbb T^3|^{1/2}\|\psi\|_{L^\infty(I)}\|\beta'\|_{L^\infty(\mathbb R)}\\
&\quad+\|\psi\|_{L^\infty(I)}\|\beta''\|_{L^\infty(\mathbb R)}\|\nabla u_i\|_{L^2((0,T)\times\mathbb T^3)}.
\ea\ee
Since $I\times\mathbb T^3$ has finite measure, $\|\Phi_\varepsilon\|_{L^2(I\times\mathbb T^3)}$ is uniformly bounded as well. These are all the test bounds in Lemma \ref{lem2.8}. Consequently, applying Lemma \ref{lem2.8}, we get
\be\label{4.27}
\lim_{\varepsilon\rightarrow0}
 \int_0^T\!\!\int_{\mathbb T^3} [\partial_t(\rho u_i)^\varepsilon-(u_i\partial_t\rho)^\varepsilon-\rho\,\partial_tu_i^\varepsilon]\Phi_\varepsilon\, dx\, dt  =0.
\ee
Combining \eqref{4.10}, \eqref{4.11}, \eqref{4.15}, \eqref{4.19}, \eqref{4.20}, \eqref{4.24} and \eqref{4.27}, it is in  a position to pass to the limits in \eqref{4.9} to deduce that
\be\label{4.28}
 \begin{aligned}
 &-\int_0^T\psi'\int_{\mathbb T^3}\rho\beta(u_i)\, dx\, dt -\int_0^T\psi\int_{\mathbb T^3}\partial_t\rho\,\beta(u_i)\, dx\, dt+\int_0^T\psi\int_{\mathbb T^3}\rho u\cdot\nabla\beta(u_i)\, dx\, dt \\
 &+\int_0^T\psi\int_{\mathbb T^3}\beta''(u_i)
      [\mu|\nabla u_i|^2+(\lambda+\mu)(\operatorname{div}u)\partial_i u_i]\, dx\, dt\\
= &\int_0^T\psi\int_{\mathbb T^3}\rho^\gamma\beta''(u_i)\partial_i u_i\, dx\, dt .
 \end{aligned}
\ee
Moreover, since $\rho u,\nabla\beta(u_i)\in L^2((0,T)\times\mathbb T^3)$, $\partial_t\rho\in L^2(0,T;L^{6/5}(\mathbb T^3))$ and
$\beta(u_i)\in L^2(0,T;L^6(\mathbb T^3))$, we can show that
\be\label{4.29}
\begin{aligned}
  -\int_0^T\psi\int_{\mathbb T^3}(\partial_t\rho)\,\beta(u_i)\, dx\, dt +\int_0^T\psi\int_{\mathbb T^3}\rho u\cdot\nabla\beta(u_i)\, dx\, dt=0 .
\end{aligned}
\ee
Hence, we  deduce from \eqref{4.28}  and \eqref{4.29} that \eqref{4.4}.

\textbf{ Step 2: Truncation removal and  recover the kinetic energy.}

Using the same $\beta_R$ in \eqref{3.30} in section \ref{sec3} and following the same path, we get
\begin{equation}	\label{4.31}
	\begin{aligned}
		&-\int_0^T\psi'\int_{\mathbb T^3}\frac12\rho|u|^2\, dx\, dt  +\int_0^T\psi\int_{\mathbb T^3}
		\left[\mu|\nabla u|^2+(\lambda+\mu)|\operatorname{div}u|^2\right]\, dx\, dt\\
		=&\int_0^T\psi\int_{\mathbb T^3}\rho^\gamma\operatorname{div}u\, dx\, dt .
	\end{aligned}
\end{equation}
 Thus, the proof of Proposition \ref{pro3} is completed. 

 \end{proof}
 
 \begin{proof}[Proof of Theorem \ref{the1.3}]

As in Section \ref{sec3}, to obtain the energy identity for weak solutions of the compressible Navier-Stokes equations when the density is allowed to vanish, we next need to derive the internal-energy balance via renormalization. Compared with the vacuum-free case, since the density may vanish, we need to verify the vacuum value in Proposition \ref{pro2}. Actually, recall $S$ and $b$  in section \ref{sec3}. Substituting the density into that formula gives
\[
 b(\rho)=\frac{\rho^\gamma}{\gamma-1},\qquad
 b'(\rho)=\frac{\gamma}{\gamma-1}\rho^{\gamma-1},\qquad
 \rho b'(\rho)-b(\rho)=\rho^\gamma .
\]
At $\rho=0$, both $b(0)$ and $b'(0)$ vanish, so both sides of the last identity are zero. The renormalized continuity equation uses only $b$ and its first derivative,
\be\label{4.32}
 \partial_t b(\rho)+\operatorname{div}\big(b(\rho)u\big)
       +\big[\rho b'(\rho)-b(\rho)\big]\operatorname{div}u=0 .
\ee
In the formulation admitting $C^1$ functions whose derivatives vanish at large densities, the common function is directly admissible. For $1<\gamma<2$, $b''(r)=\gamma r^{\gamma-2}$ is unbounded as $r\rightarrow0$, while every density coefficient in this equation remains defined at $\rho=0$. Consequently, Proposition \ref{pro2} remains valid for $0\leq \rho \leq \overline{\rho}<\infty$, i.e., \eqref{4.32} holds in the sense of distributions.

Testing the equation \eqref{4.32} with $\psi\in C_c^\infty(0,T)$ in time and the constant $1$ in space, using the integration by parts gives 
\begin{equation} \label{4.33}
\begin{aligned}
 &-\int_0^T\psi'\int_{\mathbb T^3}\frac{\rho^\gamma}{\gamma-1}\, dx\, dt+\int_0^T\psi\int_{\mathbb T^3}\rho^\gamma\operatorname{div}u\, dx\, dt=0.
\end{aligned}
\end{equation}
Combining \eqref{4.31} and \eqref{4.33}, for any 	$\psi\in C_c^\infty(0,T)$, we obtain 
\begin{equation}	\label{4.34}
	\begin{aligned}
		&-\int_0^T\psi'(t)\int_{\mathbb T^3}
		\left(\frac12\rho|u|^2+\frac{\rho^\gamma}{\gamma-1}\right)\, dx\, dt\\
		&\quad+\int_0^T\psi(t)\int_{\mathbb T^3}
		\left(\mu|\nabla u|^2+(\lambda+\mu)|\operatorname{div}u|^2\right)\, dx\, dt=0.
	\end{aligned}
\end{equation}
Then, the proof of Theorem \ref{the1.3} is completed. 	
\end{proof}
\begin{proof}[Proof of Theorem \ref{the1.2}]

Due to the mass equation, we know that 
\[
 \partial_t\rho=-\operatorname{div}(\rho u)
               =-u\cdot\nabla\rho-\rho\operatorname{div}u.
\]
By virtue of the H\"older inequality and \eqref{v:spatial-assumption}, we deduce
\begin{equation}\label{4.35}
\begin{aligned}
 \|\partial_t\rho\|_{L^2(0,T;L^{6/5}(\mathbb T^3))}
 &\le \|u\|_{L^2(0,T;L^6(\mathbb T^3))}
                  \|\nabla\rho\|_{L^\infty(0,T;L^{3/2}(\mathbb T^3))}\\
 &\quad+C\|\rho\|_{L^\infty((0,T)\times\mathbb T^3)}
                   \|\operatorname{div}u\|_{L^2((0,T)\times\mathbb T^3)}.
\end{aligned}
\end{equation}
It follows that $0\le\rho\le\overline\rho$ together with $\nabla\rho\in L^\infty(0,T;L^{3/2}(\mathbb T^3))$ implies $\partial_t \rho \in L^2(0,T;L^{6/5}(\mathbb{T}^3))$. Therefore, Theorem \ref{the1.2} follows by applying Theorem \ref{the1.3}.
	
	Furthermore, Theorem \ref{the1.2} ensures that the energy is absolutely continuous and that its initial value is well defined. 
	The dissipation density in \eqref{v:total-distribution} is integrable in time. The distributional derivative of the total energy is its negative. Therefore, the total energy, initially defined almost everywhere in time, has an absolutely continuous representative on $[0,T]$. It remains to identify the value of this representative at zero.
	
	The standard weak solution has the prescribed weak traces of $\rho$ and $\rho u$ at $t=0$. The kinetic energy is lower semicontinuous under these traces because
	\begin{equation}\label{4.36}
		\int_{\mathbb T^3}\frac12\rho|u|^2\, dx
		=\sup_{w\in C^\infty(\mathbb T^3;\mathbb R^3)}
		\int_{\mathbb T^3}\left[(\rho u)\cdot w-\frac12\rho|w|^2\right]\, dx .
	\end{equation}
	Complete the square and approximate $u$ by smooth vector fields in $L^2(\mathbb T^3,\rho(t,x)\, dx)$ to obtain the formula. it remains valid when $\rho$ vanishes. Each expression inside the supremum is continuous under the weak density and momentum traces. The internal energy is lower semicontinuous by convexity of $r^\gamma$.	 
	Consequently, as $ t\rightarrow 0 $ along a set of full measure, the initial energy is bounded above by the lower limit of the energy.	
	On the other hand, the energy inequality gives the reverse bound,
	\[
	\begin{aligned}
		&\int_{\mathbb T^3}\left(\frac12\rho|u|^2+\frac{\rho^\gamma}{\gamma-1}\right)(t)\, dx+\int_0^t\!\!\int_{\mathbb T^3}
		\left[\mu|\nabla u|^2+(\lambda+\mu)|\operatorname{div}u|^2\right]\, dx\, d\tau\\
		&\le
		\int_{\mathbb T^3}\left(\frac12\rho_0|u_0|^2+\frac{\rho_0^\gamma}{\gamma-1}\right)\, dx .
	\end{aligned}
	\]
	The dissipation integral tends to zero as $t\rightarrow0$. These two inequalities show that the initial value of the absolutely continuous energy coincides with the prescribed initial energy.  
\end{proof}

\section*{Acknowledgement}
We  appreciate Prof. Shujuan Wang for sharing Prof. Zhilei Liang's conference presentation slides  \cite{[Liangreport]} at Jimei University on October 31, 2026.  
We have learned that Liang  showed that $\mu>\max\{\f{3\lambda}{29},0\}$ and $0\leq \rho\leq\bar{\rho}<\infty$ imply the energy equality of the compressible
isentropic Navier-Stokes equations on November 2nd. It is worth remarking that the proof of this paper is complete different from that due to Liang. Our motivation mainly stems from the recent
sufficient criteria based on the pressure for energy conservation in the incompressible
Navier--Stokes system in  \cite{[WWY26]}. Wang was partially supported by  the National Natural
 Science Foundation of China under grant (No. 11971446, No. 12071113   and  No.  11601492). Ye was partially supported by the National Natural Science Foundation of China  under grant (No.11701145) and China Postdoctoral Science Foundation (No. 2020M672196).

\end{document}